\documentclass[preprint,10pt]{elsarticle}

\usepackage[utf8]{inputenc}
\usepackage{amsmath,amssymb,amsthm,mathrsfs}
\usepackage{graphicx}
\usepackage{algorithm,algpseudocode}
\usepackage{booktabs,multirow}
\usepackage{caption}
\usepackage{xcolor}
\usepackage[hidelinks]{hyperref}
\hypersetup{pdfauthor={Ning Tang and Zhichao Peng},
  pdftitle={Analysis and Adaptive Construction of Multispace Reduced Basis Preconditioners for Flexible Krylov Methods}}

\makeatletter
\let\ps@pprintTitle\ps@plain
\makeatother

\newtheorem{thm}{Theorem}[section]
\newtheorem{cor}[thm]{Corollary}
\newtheorem{lem}[thm]{Lemma}

\newtheorem{rem}[thm]{Remark}
\newtheorem{prop}[thm]{Proposition}

\newsavebox{\msrbtablebox}
\newenvironment{msrbtable}
  {\begin{lrbox}{\msrbtablebox}}
  {\end{lrbox}%
   \ifdim\wd\msrbtablebox>\linewidth
     \resizebox{\linewidth}{!}{\usebox{\msrbtablebox}}%
   \else
     \usebox{\msrbtablebox}%
   \fi}

\newcommand{\BA}{\mathbf{A}}

\newcommand{\WBA}{\widetilde{\mathbf{A}}}
\newcommand{\BQ}{\mathbf{Q}}

\newcommand{\Bupsilon}{\boldsymbol{\upsilon}}
\newcommand{\bx}{\mathbf{x}}
\newcommand{\bd}{\mathbf{d}}
\newcommand{\bu}{\mathbf{u}}
\newcommand{\bw}{\mathbf{w}}

\newcommand{\wbb}{\widetilde{\mathbf{b}}}

\newcommand{\bnu}{\boldsymbol{\nu}}

\newcommand{\brho}{\boldsymbol{\rho}}

\newcommand{\br}{\boldsymbol{r}}
\newcommand{\bq}{\boldsymbol{q}}

\newcommand{\bvarepsilon}{\boldsymbol{\varepsilon}}

\newcommand{\BC}{{\mathbf{C}} }
\newcommand{\BM}{{\mathbf{M}} }
\newcommand{\BH}{{{\mathbf{H}}}}

\newcommand{\BZ}{{\mathbf{Z}}}

\newcommand{\bmu}{{\boldsymbol{\mu}}}
\newcommand{\be}{{\mathbf{e}}}
\newcommand{\bz}{{\mathbf{z}}}
\newcommand{\by}{{\mathbf{y}}}

\newsavebox{\msrbplot}
\newcommand{\msrbshowpanel}[2][0pt]{%
  \usebox{\msrbplot}%
  \ifdim#1>0pt
    \llap{\raisebox{\dimexpr\ht\msrbplot-#1\relax}[0pt][0pt]{%
      \makebox[\linewidth][l]{\hspace{.165\linewidth}\color{white}\rule{.733\linewidth}{\dimexpr#1+2pt\relax}}}}%
  \fi\par
  \vspace{1pt}{\small\bfseries (#2)\par}}

\begin{document}
\begin{frontmatter}

\title{Analysis and Adaptive Construction of Multispace Reduced Basis Preconditioners for Flexible Krylov Methods}

\author{Ning Tang}
\ead{ntangad@connect.ust.hk}
\author{Zhichao Peng\corref{cor1}}
\ead{pengzhic@ust.hk}
\cortext[cor1]{Corresponding author.}

\affiliation{organization={Department of Mathematics, The Hong Kong University of Science and Technology},
            addressline={Clear Water Bay, Kowloon},
            city={Hong Kong},
            country={China}
}

\begin{abstract}
Multispace reduced basis (MSRB) preconditioners accelerate parametric linear solves using iteration-dependent reduced-order models (ROMs) that account for how the underlying ROMs affect the iteration trajectory. However, existing convergence analyses mainly focus on Richardson iteration. To address this gap, we develop iteration-wise ROM accuracy criteria for MSRB-preconditioned flexible Krylov methods to guide adaptive basis construction. For the flexible generalized minimal residual method (FGMRES), we derive a sufficient ROM accuracy condition from a one-step residual bound to ensure a prescribed residual reduction at each iteration. For symmetric positive definite systems, we extend MSRB preconditioning to the flexible conjugate gradient method (FCG) and establish an exact one-step energy-error relation. To reduce offline costs, we develop a sweep-free defect bound for radiative transfer equations and an incremental Cholesky strategy for FCG that reuses existing operator blocks and Cholesky factors during tolerance selection.

Numerical experiments on radiative transfer and three-dimensional diffusion benchmarks demonstrate that the proposed bounds effectively capture solver convergence. Adaptive tolerance selection reduces basis storage by $19\%$--$31\%$ compared with uniformly tight SVD tolerances in the lattice and anisotropic diffusion benchmarks. For unseen parameter values, the proposed solvers achieve online speedups of $2.8$--$4.1\times$ over the generalized minimal residual method (GMRES) with diffusion synthetic acceleration for radiative transfer and $2.7$--$3.0\times$ over FCG with geometric multigrid for diffusion.
\end{abstract}


\end{frontmatter}

\section{Introduction}
Multi-query problems, including sensitivity analysis, design optimization, inverse problems, and uncertainty quantification,  require repeated solutions of parametric PDEs with varying material properties, boundary conditions, or geometries.  High-fidelity discretizations often lead to large-scale linear systems, further increasing the computational burden of repeated solves. Preconditioned Krylov methods provide an effective approach to solving such systems \cite{saad2003iterative}, but their convergence depends strongly on the choice of preconditioner.

In parametric problems, reduced-order models (ROMs) \cite{benner2015survey} can support efficient preconditioning by exploiting low-dimensional structures across parameterized solutions.  A common strategy is to use an offline–online decomposition: representative high-fidelity snapshots are collected offline to construct reduced bases, which are then used for effective preconditioning online. Examples include preconditioners in  \cite{pasetto2017reduced,nguyen2018reduced,santo2018multi}, low-rank approximations of local boundary-to-boundary maps for  Schwarz iterations \cite{chen2021low},  synthetic acceleration for radiative transfer \cite{peng2024reduced,peng2025flexible,tang2025synthetic}, and Krylov subspace recycling or deflation  \cite{benner2011recycling,carlberg2016krylov,cortes2018pod}.  Meanwhile, offline-free methods construct reduced representations on the fly, including online greedy basis construction for parallel-in-time systems \cite{liu2022rom} and DMD-based preconditioners built from data generated during Richardson iteration \cite{mcclarren2022data} or implicit time marching \cite{liu2026fly}.

Among these approaches, a key distinction lies in how the reduced spaces interact with the iteration trajectory. Here, we focus on multispace reduced basis (MSRB) preconditioning \cite{santo2018multi}, a two-level approach that combines a fine-level update with a reduced-space correction, where each reduced space is built from correction snapshots that account for earlier ROM preconditioners. Our work \cite{tang2025synthetic} adapts this trajectory-aware construction to radiative transfer by incorporating transport sweeps \cite{Adams2002FastIM}, thereby avoiding the substantial online overhead of a direct extension. It also shows that neglecting earlier ROM preconditioners during offline training can lead to a mismatch between offline and online trajectories, reducing preconditioner effectiveness. However, existing MSRB convergence analyses primarily concern Richardson iteration, leaving open the question of how ROM accuracy in turn affects the convergence of flexible Krylov methods.

To address this gap, we view each preconditioning action as
an approximate inverse and relate its error to the one-step
convergence of flexible Krylov methods.
Building on the one-step residual bound for FGMRES ~\cite{guttel2025stabilizing}, we derive a sufficient condition on ROM accuracy for achieving a prescribed residual reduction at each iteration.
For symmetric positive definite (SPD) systems, we extend MSRB preconditioning to the flexible conjugate gradient method (FCG) and analyze how ROM accuracy and FCG orthogonalization jointly determine the one-step energy-error reduction.

Guided by these analytical results, we adapt the ROM accuracy at each iteration to meet prescribed convergence targets while limiting basis growth. To further reduce the offline cost of adaptive basis construction, we develop efficient strategies for evaluating the ROM accuracy criteria. For radiative transfer equations (RTEs), we derive a sweep-free bound on the FGMRES preconditioning defect. For MSRB-FCG, we exploit the nested structure of the reduced spaces to evaluate the ROM approximation error through incremental Cholesky updates. The main theoretical results have also been formally verified in Lean~4, with the proofs available in the accompanying code repository.

Numerical experiments on radiative transfer and three-dimensional diffusion benchmarks show that the proposed bounds effectively capture solver convergence. For unseen parameters, adaptive MSRB achieves online speedups of $2.8$--$4.1\times$ over GMRES with diffusion synthetic acceleration (GMRES-DSA) for radiative transfer and $4.8$--$5.3\times$ over standard CG for diffusion. Compared with MSRB using uniformly tight SVD tolerances, adaptive MSRB requires $19\%$--$31\%$ fewer basis vectors at the cost of only one additional transport sweep or FCG iteration on average. During offline training, the sweep-free bound reduces tolerance selection time by up to $98\%$, while incremental Cholesky updates reduce the combined cost of tolerance selection and reduced operator construction by up to $63\%$.

More broadly, our method is closely related to inexact Krylov methods, which allow the accuracy of matrix-vector products or preconditioning to be relaxed as iterations progress
\cite{saad1993flexible,simoncini2003theory,van2004inexact,bouras2005inexact,giraud2007convergence}. 
Likewise, our framework can use tighter accuracy requirements in early iterations for rapid convergence and loosen them later to control unnecessary basis growth.

The remainder of this paper is organized as follows. We first review reduced-order modeling and the trajectory-aware MSRB framework in Section~\ref{sec:parameter_ROM}. We then develop ROM accuracy criteria for MSRB-FGMRES and a sweep-free defect bound for radiative transfer in Section~\ref{sec:analysis_tar_fgmres}. Section~\ref{sec:extention_fcg} extends the framework to FCG and introduces an incremental Cholesky strategy for adaptive basis construction. In Section~\ref{sec:numerical_results}, we assess the sharpness of the bounds and the efficiency of the proposed methods on radiative transfer and three-dimensional diffusion problems. Finally, Section~\ref{sec:conclusion} concludes the paper.

\section{Multispace Reduced Basis Preconditioner for Parameterized Linear Systems\label{sec:parameter_ROM}}

We consider linear systems arising from high-fidelity discretizations of steady-state PDEs with parameters determining configurations such as material properties, boundary conditions or sources.  For each parameter
$\boldsymbol{\mu}\in\mathscr{P}\subset\mathbb{R}^p$, the discrete problem takes the form
\begin{equation}
\mathbf{A}_h(\boldsymbol{\mu})\mathbf{u}_h(\boldsymbol{\mu})
=\mathbf{f}_h(\boldsymbol{\mu}),
\label{eq:high_fidelity_algebraic}
\end{equation}
where $\mathbf{A}_h(\boldsymbol{\mu})\in\mathbb{R}^{N_h\times N_h}$,
$\mathbf{u}_h(\boldsymbol{\mu})\in\mathbb{R}^{N_h}$, and
$\mathbf{f}_h(\boldsymbol{\mu})\in\mathbb{R}^{N_h}$ denote the
system matrix, high-fidelity solution, and right-hand side, respectively.

When such systems need to be solved repeatedly for different parameters, projection-based reduced-order models (ROMs) \cite{quarteroni2015reduced} offer a way to reduce computational cost by exploiting low-rank structures across parameters: they construct reduced spaces from training snapshots offline and use them to provide fast low-fidelity approximations for new parameters during the online stage.
In addition to providing fast low-fidelity approximations, ROMs can serve as preconditioners by approximating errors within iterative solvers. In this section, we review the MSRB-FGMRES framework \cite{santo2018multi,tang2025synthetic} and highlight the lack of criteria for determining the reduced-basis dimension at each Krylov iteration to balance residual or error reduction against basis growth.

\subsection{Review of MSRB-FGMRES}
\label{sec:Alg_TAR_FGMRES}

The multispace reduced basis (MSRB) preconditioner \cite{santo2018multi} combines a fine-level update with a ROM coarse correction at each iteration. Since each ROM influences subsequent corrections, the ROMs are constructed sequentially along the resulting trajectories during offline training.

We next outline the offline and online stages of MSRB-FGMRES \cite{santo2018multi}. For simplicity, we assume that the system matrix admits an affine decomposition
\begin{equation}
\mathbf{A}_h(\boldsymbol{\mu})
    = \sum_{q=1}^{Q_a}
    \Theta_q^{a}(\boldsymbol{\mu})\,\mathbf{A}_{h,q},
\label{eq:affine_decomposition}
\end{equation}
where $\Theta_q^{a}(\boldsymbol{\mu})$ are scalar functions and
$\mathbf{A}_{h,q}\in\mathbb{R}^{N_h\times N_h}$ are parameter-independent
matrices, allowing the reduced matrix components to be precomputed offline.
To simplify notation, we drop the subscript $h$ hereafter.

\textbf{Offline stage of MSRB-FGMRES.}
For each parameter in the training set
$\mathscr{P}_{\mathrm{train}}=\{\boldsymbol{\mu}_i\}_{i=1}^{N_{\mathrm{train}}}\subset\mathscr{P}$,
we compute the high-fidelity solution $\mathbf{u}^*$ and choose an initial guess $\mathbf{u}_0$. Assuming that
$\mathbf{A}$ is nonsingular and  suppressing parameter dependence,
we initialize the Arnoldi process for each nonzero initial residual by
\begin{equation}
    \mathbf{r}_0=\mathbf{f}-\mathbf{A}\mathbf{u}_0,
    \qquad \beta=\|\mathbf{r}_0\|_2,
    \qquad \mathbf{q}_1=\mathbf{r}_0/\beta.
\end{equation}
Let $N_w$ be the maximum number of ROM-preconditioned iterations, and let $\mathscr{P}_m$ be the active training set at iteration $m$. Initially,
$\mathscr{P}_1$ contains all training parameters with nonzero
initial residuals. At each iteration $1\leq m\leq N_w$, we perform
the following three steps. If $\mathscr{P}_m=\emptyset$, the
construction terminates early with $N_w=m-1$.

\begin{enumerate}
    \item \textit{Generate correction snapshots.}
For each  training parameter $\boldsymbol{\mu}\in\mathscr{P}_m$, we start with the Arnoldi
vector $\mathbf{q}_m$ and its exact inverse action $\boldsymbol{\eta}_m$, satisfying
\begin{equation}
 \mathbf{A}\boldsymbol{\eta}_m=\mathbf{q}_m.
    \label{eq:msrb_fgmres_ideal_action}
\end{equation}
Initially, $\boldsymbol{\eta}_1=(\mathbf{u}^*-\mathbf{u}_0)/\beta$ is computed from the stored high-fidelity solution. Subsequent pairs $(\mathbf{q}_m,\boldsymbol{\eta}_m)$ are obtained from the preceding Arnoldi update.
We then apply the fine-level preconditioner to $\mathbf{q}_m$ and compute the corresponding residual $\mathbf{s}_m$:
\begin{equation}
    \mathbf{z}_m^{\mathrm{fine}}
    =\mathbf{P}_{\mathrm{fine}}^{-1}\mathbf{q}_m,
    \qquad
    \mathbf{s}_m
    =\mathbf{q}_m-\mathbf{A}\mathbf{z}_m^{\mathrm{fine}}.
\end{equation}
The remaining error yields the exact coarse correction $\delta\mathbf{u}_m
    =\mathbf{A}^{-1}\mathbf{s}_m
    =\boldsymbol{\eta}_m-\mathbf{z}_m^{\mathrm{fine}},$
which serves as the correction snapshot for $\boldsymbol{\mu}$.

    \item \textit{Construct the reduced basis and operators.}
    We first normalize each nonzero correction snapshot from Step~1 to unit Euclidean norm, leaving zero snapshots unchanged, and assemble the snapshot matrix
    \begin{equation}
        \mathbf{C}_m
        =\left[\widehat{\delta\mathbf{u}}_m(\boldsymbol{\mu})
        \right]_{\boldsymbol{\mu}\in\mathscr{P}_m}
        \in\mathbb{R}^{N_h\times|\mathscr{P}_m|}.
        \label{eq:msrb_fgmres_snapshot_matrix}
    \end{equation}
    If $\mathbf{C}_m=\mathbf{0}$, we set $\ell_m=0$ and
    $\mathbf{G}_m=\mathbf{0}$ and proceed directly to Step~3.
    Otherwise, we compute the singular value decomposition (SVD)
$\mathbf{C}_m=\mathbf{W}_m\boldsymbol{\Sigma}_m\mathbf{V}_m^T$,
with singular values
$\sigma_{m,1}\geq\cdots\geq\sigma_{m,N_{s,m}}\geq0$,
where $N_{s,m}=\min(N_h,|\mathscr{P}_m|)$.
Given an SVD tolerance $\varepsilon_{\mathrm{svd}}$, we construct
the proper orthogonal decomposition (POD) basis $\mathbf{W}_{m,\ell_m}=\mathbf{W}_m(:,1:\ell_m)$, where $\ell_m$ is the smallest integer satisfying
\begin{equation}
    \frac{\sum_{i=1}^{\ell_m}\sigma_{m,i}^2}
    {\sum_{i=1}^{N_{s,m}}\sigma_{m,i}^2}
    \geq 1-\varepsilon_{\mathrm{svd}}^2.
    \label{eq:pod_truncation_strategy}
\end{equation}
We then approximate the coarse correction by Galerkin projection
$\delta\mathbf{u}_{m,\ell_m}=\mathbf{G}_m\mathbf{s}_m$, where
\begin{equation}
    \mathbf{G}_m
    =\mathbf{W}_{m,\ell_m}
    \bigl(\mathbf{W}_{m,\ell_m}^T
    \mathbf{A}\mathbf{W}_{m,\ell_m}\bigr)^{-1}
    \mathbf{W}_{m,\ell_m}^T,
\end{equation}
assuming that the reduced matrix is nonsingular. For online use, we also store the basis and the projected matrices
$\mathbf{W}_{m,\ell_m}^T\mathbf{A}_q\mathbf{W}_{m,\ell_m}$,
$q=1,\ldots,Q_a$.

    \item \textit{Advance the Arnoldi process.}
    For each  $\boldsymbol{\mu}\in\mathscr{P}_m$,
    we combine the fine-level update with the ROM coarse correction
    to obtain the preconditioned vector
    \begin{equation}
        \mathbf{z}_m
        =\mathbf{z}_m^{\mathrm{fine}}+\mathbf{G}_m\mathbf{s}_m
        =\mathbf{M}_{\mathrm{ROM},m}^{-1}\mathbf{q}_m,
    \end{equation}
    where the two-level preconditioner is
    \begin{equation}
        \mathbf{M}_{\mathrm{ROM},m}^{-1}
        =\mathbf{P}_{\mathrm{fine}}^{-1}
        +\mathbf{G}_m
        \bigl(\mathbf{I}-\mathbf{A}
        \mathbf{P}_{\mathrm{fine}}^{-1}\bigr).
        \label{eq:msrb_fgmres_preconditioner}
    \end{equation}
    We then orthogonalize $\mathbf{w}=\mathbf{A}\mathbf{z}_m$ using modified Gram--Schmidt for $i=1,\ldots,m$
    \begin{equation}
        h_{i,m}=\mathbf{q}_i^T\mathbf{w},
        \qquad
        \mathbf{w}\leftarrow\mathbf{w}-h_{i,m}\mathbf{q}_i.
    \end{equation}
    We set $h_{m+1,m}=\|\mathbf{w}\|_2$ and remove from $\mathscr{P}_m$ all parameters for which FGMRES has converged or $h_{m+1,m}=0$, yielding $\mathscr{P}_{m+1}$. For $m<N_w$ and each $\boldsymbol{\mu}\in\mathscr{P}_{m+1}$, we update the Arnoldi vector and its inverse action via
    \begin{align}
        \mathbf{q}_{m+1}
        &=\frac{\mathbf{w}}{h_{m+1,m}}
        =\frac{\mathbf{A}\mathbf{z}_m-
        \sum_{i=1}^{m}h_{i,m}\mathbf{q}_i}{h_{m+1,m}},
        \label{eq:msrb_fgmres_arnoldi_update}\\
        \boldsymbol{\eta}_{m+1}
        &=\frac{\mathbf{z}_m-
        \sum_{i=1}^{m}h_{i,m}\boldsymbol{\eta}_i}{h_{m+1,m}}.
        \label{eq:msrb_fgmres_inverse_action_update}
    \end{align}
    Equation~\eqref{eq:msrb_fgmres_inverse_action_update}
    follows from applying $\mathbf{A}^{-1}$ to
    \eqref{eq:msrb_fgmres_arnoldi_update} and using
    $\boldsymbol{\eta}_i=\mathbf{A}^{-1}\mathbf{q}_i$, allowing us to generate correction snapshots at the next level without additional high-fidelity solves.
\end{enumerate}

\textbf{Online stage of MSRB-FGMRES.}
For a new parameter $\boldsymbol{\mu}\in\mathscr{P}$, we assemble the reduced matrices using the affine decomposition \eqref{eq:affine_decomposition} and the projected components stored in Step~2 as follows:
\begin{equation}
    \mathbf{W}_{m,\ell_m}^T\mathbf{A}(\boldsymbol{\mu})
    \mathbf{W}_{m,\ell_m}
    =
\sum_{q=1}^{Q_a}\Theta_q^a(\boldsymbol{\mu})
    \bigl(\mathbf{W}_{m,\ell_m}^T\mathbf{A}_q
    \mathbf{W}_{m,\ell_m}\bigr).
\end{equation}
The resulting preconditioners $\mathbf{M}_{\mathrm{ROM},m}^{-1}$
are used in FGMRES (Algorithm~\ref{alg:fgmres}) for the first
$N_w$ iterations. For $m>N_w$, we  switch to a conventional preconditioner $\mathbf{M}_{\mathrm{c}}^{-1}$, such as algebraic multigrid (AMG) \cite{ruge1987algebraic}.

\subsection{Motivation and Limitations \label{sec:limitation}}
Existing MSRB analysis relates ROM accuracy to the convergence of preconditioned Richardson iteration \cite{santo2018multi} but offers limited guidance on controlling ROM accuracy for flexible Krylov methods. Moreover, the POD truncation criterion in \eqref{eq:pod_truncation_strategy} controls only snapshot approximation accuracy rather than outer convergence. A fixed SVD tolerance may therefore yield unnecessarily large bases or insufficient acceleration. This motivates an iteration-wise analysis of how ROM accuracy affects Krylov convergence, with the goal of balancing convergence and basis growth.

To enable such an analysis, we view ROM-based preconditioning as an approximation to exact inverse preconditioning, which yields one-step convergence of flexible Krylov methods in exact arithmetic \cite{saad2003iterative}. For an iteration-dependent preconditioner $\mathbf{M}_m^{-1}$, we quantify this approximation error through the preconditioning defect:
\begin{equation}
    \mathbf{M}_m^{-1}\mathbf{q}_m = \mathbf{A}^{-1}\mathbf{q}_m + \mathbf{A}^{-1}\boldsymbol{\varepsilon}_m, \quad \textrm{where}\quad \boldsymbol{\varepsilon}_m := \mathbf{A}\mathbf{M}_m^{-1}\mathbf{q}_m - \mathbf{q}_m=\mathbf{A}\mathbf{z}_m-\mathbf{q}_m.
    \label{eq:varepsilon_def}
\end{equation}
By relating the defect norm $\|\boldsymbol{\varepsilon}_m\|_2$ to one-step residual or energy-error reduction, we establish a convergence-based framework for guiding offline reduced-basis construction. This framework is first developed for FGMRES through a residual analysis in Sec.~\ref{sec:analysis_tar_fgmres} and then extended to FCG through an energy-error analysis in Sec.~\ref{sec:extention_fcg}.

\section{Convergence-Based Accuracy Control for MSRB-FGMRES \label{sec:analysis_tar_fgmres}}
Building on the MSRB framework in Sec.~\ref{sec:parameter_ROM},
we seek a computable condition on the preconditioning defect that
guarantees a prescribed one-step residual reduction:
\begin{equation}
    \|\br_m^{\mathrm{FG}}\|_2
    \leq \tau_{\mathrm{rel},m}\|\br_{m-1}^{\mathrm{FG}}\|_2,
    \qquad 0<\tau_{\mathrm{rel},m}<1.
\end{equation}
We first recall the FFOM-based residual bound of \cite{vuik1995new,guttel2025stabilizing} in Sec.~\ref{sec:fgmres_estimate} and then use it to derive an accuracy criterion for adaptive basis construction in Sec.~\ref{sec:fgmres_strategy}.

A practical implementation also requires efficient defect evaluation during offline basis construction. This is particularly challenging for parametric radiative transfer equations (RTEs), where direct evaluation requires transport sweeps over all angular directions for each candidate basis \cite{Adams2002FastIM}. To avoid this overhead, we derive a sweep-free defect bound in Sec.~\ref{sec:specific_rte_bound}.

\subsection{One-step residual bound for FGMRES}
\label{sec:fgmres_estimate}

\textbf{FGMRES and FFOM.}
FGMRES \cite{saad1993flexible} and FFOM \cite{vuik1995new} share the flexible Arnoldi process (Algorithm~\ref{alg:fgmres}). After $m$ iterations without breakdown, we have
\begin{equation}
\mathbf A\mathbf Z_m=\mathbf Q_{m+1}\widetilde{\mathbf H}_m,
\end{equation}
where $\mathbf Z_m=[\mathbf z_1,\ldots,\mathbf z_m]$ and $\mathbf Q_{m+1}=[\mathbf q_1,\ldots,\mathbf q_{m+1}]$ contain the preconditioned vectors and orthonormal Arnoldi vectors, respectively, and $\widetilde{\mathbf H}_m$ is the upper Hessenberg matrix of Arnoldi coefficients.

\begin{algorithm}[ht]
\caption{FGMRES with auxiliary FFOM residual norms~\cite{saad1993flexible,vuik1995new}}
\label{alg:fgmres}
\normalsize
\begin{algorithmic}[1]
\Statex \textbf{Input:} System $\BA\bu=\mathbf{f}$, initial guess $\bu_0$, preconditioners $\{\BM_m^{-1}\}_{m=1}^{N}$,
\Statex \phantom{\textbf{Input:} }iteration limit $N$, and absolute residual tolerance $\mathrm{tol}$.
\State \textbf{Initialization:} $\br_0\gets\mathbf{f}-\BA\bu_0,\; \beta\gets\|\br_0\|_2$
\If{$\beta\leq\mathrm{tol}$}
    \State \Return $\bu_0$
\EndIf
\State $\bq_1\gets\br_0/\beta$
\For{$m=1,\ldots,N$}
    \State $\bz_m\gets\BM_m^{-1}\bq_m,\quad \bw\gets\BA\bz_m$
    \Statex \hspace*{\algorithmicindent}\textbf{Arnoldi orthogonalization}
    \For{$k=1,\ldots,m$}
        \State $h_{k,m}\gets\bq_k^T\bw,\quad \bw\gets\bw-h_{k,m}\bq_k$
    \EndFor
    \State $h_{m+1,m}\gets\|\bw\|_2$
    \State Update $\BZ_m$ and $\widetilde{\BH}_m$, then set $\BH_m\gets\widetilde{\BH}_m(1:m,1:m)$.
    \Statex \hspace*{\algorithmicindent}\textbf{- FGMRES:}
    \State Choose $\by_m^{\mathrm{FG}}\in
        \arg\min_{\by}\|\beta\be_1-\widetilde{\BH}_m\by\|_2$, $\|\br_m^{\mathrm{FG}}\|_2
        =\|\beta\be_1-\widetilde{\BH}_m\by_m^{\mathrm{FG}}\|_2$.
    \Statex \hspace*{\algorithmicindent}\textbf{- Auxiliary FFOM:}
    \If{$\BH_m$ is nonsingular}
        \State Solve $\BH_m\by_m^{\mathrm{FF}}=\beta\be_1$, and compute $\|\br_m^{\mathrm{FF}}\|_2
            =|h_{m+1,m}\be_m^T\by_m^{\mathrm{FF}}|$.
    \EndIf
    \If{$\|\br_m^{\mathrm{FG}}\|_2\leq\mathrm{tol}$ \textbf{or} $h_{m+1,m}=0$}
        \State \textbf{break}
    \EndIf
    \State $\bq_{m+1}\gets\bw/h_{m+1,m}$
\EndFor
\State \Return $\bu_m=\bu_0+\BZ_m\by_m^{\mathrm{FG}}$
\end{algorithmic}
\end{algorithm}

Both methods seek an iterate of the form $\bu_m=\bu_0+\BZ_m\by_m$ but use different residual conditions
to determine $\by_m$. FGMRES minimizes the Euclidean residual norm, whereas FFOM imposes the Galerkin condition
$\BQ_m^T\br_m^{\mathrm{FF}}=\mathbf{0}$, leading to
$\BH_m\by_m^{\mathrm{FF}}=\beta\be_1$, where
$\BH_m=\widetilde{\BH}_m(1:m,1:m)$.
When $\mathbf H_m$ is nonsingular, the  Arnoldi relation gives
\begin{equation}
    \br_m^{\mathrm{FF}}
    =-h_{m+1,m}\gamma_m\bq_{m+1},
    \quad
    \|\br_m^{\mathrm{FF}}\|_2
    =|h_{m+1,m}\gamma_m|,
    \quad
    \gamma_m:=\be_m^T\by_m^{\mathrm{FF}}.
    \label{eq:ffom_residual}
\end{equation}
Thus, $\br_m^{\mathrm{FF}}$ is parallel to $\bq_{m+1}$, and its norm follows directly from the Arnoldi coefficients without forming $\mathbf u_m^{\mathrm{FF}}$.

\textbf{One-step residual bound.}
We next use \eqref{eq:ffom_residual} to recover the FGMRES residual bound from \cite{vuik1995new,guttel2025stabilizing} in terms of the preconditioning defect $\bvarepsilon_m=\BA\bz_m-\bq_m$. For completeness, we include the proof of this bound.

\begin{prop}[FFOM-based one-step residual bound
\cite{vuik1995new,guttel2025stabilizing}]
\label{prop:one_step_res}
Suppose that FGMRES reaches iteration $m$ without prior
convergence or Arnoldi breakdown, and that
$\BH_{m-1}$ is nonsingular for $m\geq2$. Then, with
$\br_0^{\mathrm{FF}}=\br_0$, we have
\begin{equation}
    \|\br_m^{\mathrm{FG}}\|_2
    \leq
    \|\br_{m-1}^{\mathrm{FF}}\|_2
    \|\bvarepsilon_m\|_2.
    \label{eq:bd_fgmres}
\end{equation}
\end{prop}

\begin{proof}
Let $c_0=\beta$ and $c_{m-1}=-h_{m,m-1}\gamma_{m-1}$ for $m\geq2$. Then \eqref{eq:ffom_residual} gives
\begin{equation}
    \br_{m-1}^{\mathrm{FF}}=c_{m-1}\bq_m,
    \qquad
    |c_{m-1}|=\|\br_{m-1}^{\mathrm{FF}}\|_2.
\end{equation}
Consider the candidate iterate
$\widehat{\bu}_m=\bu_{m-1}^{\mathrm{FF}}+c_{m-1}\bz_m$,
with $\bu_0^{\mathrm{FF}}=\bu_0$. Its residual satisfies
\begin{equation}
    \mathbf{f}-\BA\widehat{\bu}_m
    =\br_{m-1}^{\mathrm{FF}}-c_{m-1}\BA\bz_m
    =-c_{m-1}\bvarepsilon_m.
\end{equation}
Since $\widehat{\bu}_m\in\bu_0+\operatorname{span}(\BZ_m)$,
the minimum-residual property of FGMRES yields
\begin{equation}
    \|\br_m^{\mathrm{FG}}\|_2
    \leq |c_{m-1}|\|\bvarepsilon_m\|_2
    =\|\br_{m-1}^{\mathrm{FF}}\|_2\|\bvarepsilon_m\|_2.
    \qedhere
\end{equation}
\end{proof}

Since the previous FFOM residual is already available, we can use \eqref{eq:bd_fgmres} to derive a sufficient condition on the preconditioning defect for a prescribed one-step reduction in the FGMRES residual norm. This condition guides adaptive ROM construction in the next subsection.

\subsection{Accuracy-Guided ROM Construction for MSRB-FGMRES}
\label{sec:fgmres_strategy}

We now translate the one-step residual bound into a computable criterion for adaptive basis selection.

\begin{cor}[Accuracy criterion for ROM-based preconditioning]
\label{cor:rom_accuracy}
Under the assumptions of Proposition~\ref{prop:one_step_res}, let $0<\tau_{\mathrm{rel},m}<1$ be a prescribed residual-reduction factor at the $m$-th iteration. With $\br_0^{\mathrm{FG}}=\br_0^{\mathrm{FF}}=\br_0 $, we have, for $m\geq1$,
\begin{equation}
    \|\bvarepsilon_m\|_2
    \leq \tau_{\mathrm{rel},m}
    \frac{\|\br_{m-1}^{\mathrm{FG}}\|_2}
         {\|\br_{m-1}^{\mathrm{FF}}\|_2}
    \quad\textit{implies that}\quad
    \frac{\|\br_m^{\mathrm{FG}}\|_2}
         {\|\br_{m-1}^{\mathrm{FG}}\|_2}
    \leq \tau_{\mathrm{rel},m}.
    \label{eq:bd_inexactness_fgmres}
\end{equation}
\end{cor}
The admissible defect norm therefore depends on both the prescribed reduction target and the residual ratio from the preceding iteration, which reflects the influence of earlier preconditioners.

\textbf{Adaptive ROM construction.}
We modify Step~2 of the offline stage in Sec.~\ref{sec:Alg_TAR_FGMRES}
by adaptively selecting the SVD tolerance at each iteration $m=1,\ldots,N_w$.
Starting with $\varepsilon_{\mathrm{svd},m}=\varepsilon_{\mathrm{svd}}^{\mathrm{init}}$,
we construct a candidate basis $\mathbf{W}_{m,\ell}$
using \eqref{eq:pod_truncation_strategy}. For each $\bmu\in\mathscr{P}_m$, we define the scaled defect norm
\begin{equation}
    \mathcal{R}_{m,\ell}(\bmu)
    :=
    \frac{\|\br_{m-1}^{\mathrm{FF}}(\bmu)\|_2}
         {\|\br_{m-1}^{\mathrm{FG}}(\bmu)\|_2}
    \|\bvarepsilon_{m,\ell}(\bmu)\|_2,
    \label{eq:adaptive_indicator}
\end{equation}
where $\bvarepsilon_{m,\ell}(\bmu)
=\BA(\bmu)\bz_{m,\ell}(\bmu)-\bq_m(\bmu)$,
and $\bz_{m,\ell}$ is the preconditioned vector obtained
using the candidate basis.
By Corollary~\ref{cor:rom_accuracy}, we accept the basis if
\begin{equation}
    \max_{\bmu\in\mathscr{P}_m}
    \mathcal{R}_{m,\ell}(\bmu)
    \leq\tau_{\mathrm{rel},m}.
    \label{eq:adaptive_acceptance}
\end{equation}
Otherwise, we tighten the tolerance via
$\varepsilon_{\mathrm{svd},m}\leftarrow
\alpha_{\mathrm{svd}}\varepsilon_{\mathrm{svd},m}$,
with $0<\alpha_{\mathrm{svd}}<1$, and repeat until the criterion is met or all available POD modes are retained. In the latter case, the target reduction is not guaranteed unless the criterion holds. Algorithm~\ref{alg:adaptive_svd_tolerance} summarizes this procedure.

\begin{algorithm}[htbp]
\caption{Accuracy-guided ROM construction for MSRB-FGMRES}
\label{alg:adaptive_svd_tolerance}
\normalsize
\begin{algorithmic}[1]
\Statex \textbf{Input:} Iteration $m$, SVD of $\BC_m$, Arnoldi data,
        active training set $\mathscr{P}_m$,
\Statex \phantom{\textbf{Input:} }tolerance $\varepsilon_{\mathrm{svd}}^{\mathrm{init}}$, factor $0<\alpha_{\mathrm{svd}}<1$,
        and target $\tau_{\mathrm{rel},m}$.
\State $\varepsilon_{\mathrm{svd},m}\gets\varepsilon_{\mathrm{svd}}^{\mathrm{init}}$\;(default $0.1$)
\While{\textbf{true}}
    \State Construct the candidate $\mathbf{W}_{m,\ell}$ using \eqref{eq:pod_truncation_strategy}
           with tolerance $\varepsilon_{\mathrm{svd},m}$.
    \For{each $\bmu\in\mathscr{P}_m$}
        \State Evaluate the defect norm $\|\bvarepsilon_{m,\ell}(\bmu)\|_2$ with candidate $\mathbf{W}_{m,\ell}$.
        \State Compute $\mathcal{R}_{m,\ell}(\bmu)$ using \eqref{eq:adaptive_indicator}.
    \EndFor
    \If{\eqref{eq:adaptive_acceptance} holds \textbf{or} all available POD modes are retained}
        \State $\ell_m\gets\ell$
        \State \textbf{break}
    \EndIf
    \State $\varepsilon_{\mathrm{svd},m}\gets
           \alpha_{\mathrm{svd}}\varepsilon_{\mathrm{svd},m}$
\EndWhile
\State \Return $\varepsilon_{\mathrm{svd},m}$, $\mathbf{W}_{m,\ell_m}$,
       and whether \eqref{eq:adaptive_acceptance} holds.
\end{algorithmic}
\end{algorithm}

\textbf{Efficient defect evaluation.}
Algorithm~\ref{alg:adaptive_svd_tolerance}  progressively tightens the SVD tolerance to improve ROM accuracy until the acceptance criterion is met. For each candidate basis, direct defect evaluation via \eqref{eq:varepsilon_def} requires one application each of the candidate preconditioner and the system operator $\mathbf{A}$. Repeated evaluations may therefore incur substantial offline overhead. To control this overhead, we consider two complementary strategies:
\begin{enumerate}
    \item \textit{Reducing the number of evaluations.}
    Evaluate each candidate basis on a fixed subset
$\mathscr{P}_{\mathrm{eva},m}\subseteq\mathscr{P}_m$ rather than on the entire active training set.

    \item \textit{Reducing the cost per evaluation.} Replace the defect norm in \eqref{eq:adaptive_indicator}
with an inexpensive upper bound to reduce the evaluation cost
without compromising the sufficiency of the acceptance criterion.
\end{enumerate}
The second strategy is particularly appealing when an inexpensive a posteriori defect bound is available. The two strategies can also be combined.

\begin{rem}
Under the assumptions of Proposition~\ref{prop:one_step_res},
a successful offline test certifies the prescribed residual reduction only for the evaluated trajectories. The same guarantee extends to an unseen parameter provided that
\eqref{eq:bd_inexactness_fgmres} is satisfied along its own trajectory.
\end{rem}

\subsection{Sweep-Free Defect Estimation for RTEs \label{sec:specific_rte_bound}}

For radiative transfer equations (RTEs), direct defect evaluation is expensive because each application of the scalar-flux operator requires transport sweeps \cite{Adams2002FastIM} over all angular directions. To reduce this cost, we derive an efficient, sweep-free bound for the preconditioning defect norm. 

Consider the steady-state linear RTE with isotropic scattering and a homogeneous inflow boundary condition:
\begin{equation}
\begin{aligned}
&\Bupsilon\cdot\nabla_{\mathbf{x}} f(\mathbf{x},\Bupsilon)
 + \sigma_t(\mathbf{x}) f(\mathbf{x},\Bupsilon)
 = \sigma_s(\mathbf{x})\rho(\mathbf{x}) + \BQ(\mathbf{x}),\\
&\rho(\mathbf{x}) = \frac{1}{4\pi}\int_{\mathbb{S}^2}
 f(\mathbf{x},\Bupsilon)\,d\Bupsilon,\qquad
 \mathbf{x}\in\Omega,\quad \Bupsilon\in\mathbb{S}^2,
\end{aligned}
\label{eq:RTE_governing}
\end{equation}
where $f(\mathbf x,\boldsymbol\upsilon)$ is the angular flux, $\rho(\mathbf x)$ is the scalar flux, and $\BQ(\mathbf x)$ is an isotropic source. The total cross section $\sigma_t(\bx)=\sigma_a(\bx)+\sigma_s(\bx)$ comprises the absorption and scattering cross sections $\sigma_a,\sigma_s\geq0$.

Following \cite{tang2025synthetic}, we use the discrete ordinates
method \cite{azmy2010advances,spurr2001linearized} for angular discretization and the upwind discontinuous
Galerkin (DG) method \cite{guermond2010asymptotic} for spatial discretization. Let $\{\boldsymbol{\upsilon}_j\}_{j=1}^{N_\upsilon}$ denote the angular quadrature points with weights $\omega_j$ satisfying $\sum_{j=1}^{N_\upsilon}\omega_j=1$. The resulting
discrete equations are
\begin{equation}
    \label{eq:angular-flux-formulation}\mathbf{L}_j\mathbf{f}_j
    =\boldsymbol{\Sigma}_s\boldsymbol{\rho}+\mathbf{b}_j,
    \qquad
    \boldsymbol{\rho}=\sum_{j=1}^{N_{\upsilon}}\omega_j\mathbf{f}_j,
    \qquad j=1,\ldots,N_{\upsilon},
\end{equation}
where $\mathbf{L}_j=\mathbf{D}_j+\boldsymbol{\Sigma}_t$,
$\mathbf{D}_j$ is the discrete streaming operator $\bnu_j\cdot\nabla_{\bx}$, and $\boldsymbol{\Sigma}_t$ and
$\boldsymbol{\Sigma}_s$ are the total and scattering cross-section
matrices, respectively. The vector $\mathbf{b}_j$ contains the
source and inflow boundary contributions.

Eliminating $\boldsymbol{\rho}$ yields the angular-flux system
with coefficient matrix $\mathbf{A}_{\boldsymbol{\mu}}$, whose
$(j,k)$-block is $\delta_{jk}\mathbf{L}_j-\omega_k\boldsymbol{\Sigma}_s$.
Alternatively, eliminating $\mathbf{f}_j$
yields the scalar-flux system
\begin{equation}
    \widetilde{\mathbf{A}}\boldsymbol{\rho}=\widetilde{\mathbf{b}},
    \qquad
    \widetilde{\mathbf{A}}
    =\mathbf{I}-\sum_{j=1}^{N_{\upsilon}}\omega_j\mathbf{L}_j^{-1}
    \boldsymbol{\Sigma}_s,
    \qquad
    \widetilde{\mathbf{b}}
    =\sum_{j=1}^{N_{\upsilon}}\omega_j\mathbf{L}_j^{-1}\mathbf{b}_j.
    \label{eq:matrix_vec_rewrite_rho}
\end{equation}
For the meshes considered here, upwind ordering of the elements makes $\mathbf L_j$ block lower triangular. Thus, $\mathbf L_j^{-1}$ can be applied via a single matrix-free block Gauss–Seidel sweep, known as a transport sweep \cite{Adams2002FastIM}. Although the scalar-flux system has only $N_{h}$ unknowns, applying $\widetilde{\mathbf A}$ requires sweeps over all $N_\upsilon$ directions at a cost of $O(N_{h}N_\upsilon)$.

\textbf{MSRB preconditioning for RTEs.}
For RTEs, we apply FGMRES to the scalar-flux system but construct the ROM at the kinetic level. As discussed in Sec.~4.3 of \cite{tang2025synthetic}, the inverses $\mathbf L_j^{-1}$ generally make $\widetilde{\mathbf A}$ non-affine in the parameters, so online assembly of the ROM preconditioner can be costly even with standard hyper-reduction techniques. The kinetic operator $\mathbf A_{\boldsymbol\mu}$, however, inherits the affine parameter dependence of the cross sections, allowing us to precompute reduced matrix components offline and avoid additional transport sweeps during assembly.

Specifically, at the $m$-th iteration, let
$\boldsymbol{\eta}_m=\widetilde{\mathbf{A}}^{-1}\mathbf{q}_m$.
The ROM aims to approximate the scalar-flux correction
$\boldsymbol{\eta}_m-\mathbf{q}_m$.
Following Sec.~4.2.1 in \cite{tang2025synthetic},
we construct kinetic correction snapshots with angular components
\begin{equation}
    \delta\mathbf{f}_{m,j}^{*}
    =\mathbf{L}_j^{-1}\boldsymbol{\Sigma}_s\boldsymbol{\eta}_m,
    \qquad j=1,\ldots,N_{\upsilon}.
    \label{eq:kinetic_correction_snapshot}
\end{equation}
Their angular average equals the exact scalar-flux correction,
$\sum_{j=1}^{N_{\upsilon}}\omega_j\delta\mathbf{f}_{m,j}^{*}
=\boldsymbol{\eta}_m-\mathbf{q}_m$.

Applying POD to these kinetic correction snapshots across training parameters yields a reduced basis $\mathbf W_{m,\ell}\in\mathbb R^{N_\upsilon N_{h}\times\ell}$. We then approximate the kinetic correction by Galerkin projection and take its angular average to obtain the ROM preconditioner
\begin{equation}
    \mathbf{M}_{\mathrm{ROM},m,\ell}^{-1}
    =\mathbf{I}
    +\left(\sum_{j=1}^{N_{\upsilon}}\omega_j\mathbf{W}_{m,\ell}^j\right)
    \left(\mathbf{W}_{m,\ell}^T
    \mathbf{A}_{\boldsymbol{\mu}}\mathbf{W}_{m,\ell}\right)^{-1}
    \left(\sum_{j=1}^{N_{\upsilon}}\mathbf{W}_{m,\ell}^j\right)^T
    \boldsymbol{\Sigma}_s,
    \label{eq:rte_rom_preconditioner}
\end{equation}
where $\mathbf{W}_{m,\ell}^j\in\mathbb{R}^{N_h\times\ell}$ is the block for direction $\bnu_j$, and the reduced matrix is assumed to be nonsingular.

However, even with a sweep-free ROM preconditioner, direct defect evaluation via \eqref{eq:varepsilon_def} still requires applying the scalar-flux operator $\widetilde{\mathbf A}$, resulting in repeated transport sweeps as the SVD tolerance is tightened. To avoid this overhead, we derive a sweep-free bound in three steps: reformulating the defect, bounding the angular average, and combining the two results to estimate the defect norm.

\textbf{Defect reformulation via the scalar-flux correction error.} For each active training parameter at the $m$-th level, let
$\boldsymbol{\alpha}_{m,\ell}$ denote the Galerkin coefficients satisfying
\begin{equation}
    \left(\mathbf{W}_{m,\ell}^T
    \mathbf{A}_{\boldsymbol{\mu}}\mathbf{W}_{m,\ell}\right)
    \boldsymbol{\alpha}_{m,\ell}
    =
    \left(\sum_{j=1}^{N_{\upsilon}}\mathbf{W}_{m,\ell}^j\right)^T
    \boldsymbol{\Sigma}_s\mathbf{q}_m.
    \label{eq:reduced_galerkin_system}
\end{equation}
By \eqref{eq:rte_rom_preconditioner}, the difference between
the exact and ROM scalar-flux corrections is
\begin{equation}
    \begin{aligned}
        \mathbf{e}_{m,\ell}^{\rho}
        &:=\boldsymbol{\eta}_m
        -\mathbf{M}_{\mathrm{ROM},m,\ell}^{-1}\mathbf{q}_m =\boldsymbol{\eta}_m-\mathbf{q}_m
        -\left(\sum_{j=1}^{N_{\upsilon}}\omega_j\mathbf{W}_{m,\ell}^j\right)
        \boldsymbol{\alpha}_{m,\ell}.
    \end{aligned}
    \label{eq:density_correction_error}
\end{equation}
Since $\widetilde{\mathbf{A}}\boldsymbol{\eta}_m=\mathbf{q}_m$,
the preconditioning defect can be written as
\begin{equation}
    \boldsymbol{\varepsilon}_{m,\ell}
    =\widetilde{\mathbf{A}}
    \left(\mathbf{M}_{\mathrm{ROM},m,\ell}^{-1}\mathbf{q}_m
    -\boldsymbol{\eta}_m\right)
    =-\widetilde{\mathbf{A}}\mathbf{e}_{m,\ell}^{\rho}.
    \label{eq:exact_defect_representation}
\end{equation}
In the original representation \eqref{eq:varepsilon_def}, bounding the two terms separately can greatly overestimate the defect norm for accurate ROM corrections. The reformulation \eqref{eq:exact_defect_representation} allows us to derive an upper bound that vanishes with the correction error. We next exploit the properties of the directional transport operators to bound the angular average without performing transport sweeps.

\textbf{Weighted enclosure of transport solutions.}
Expanding $\widetilde{\mathbf A}$ in \eqref{eq:exact_defect_representation}
gives
\begin{equation}
    \|\boldsymbol\varepsilon_{m,\ell}\|_2
    =\left\|
        \mathbf e_{m,\ell}^{\rho}
        -\sum_{j=1}^{N_{\upsilon}}\omega_j\mathbf L_j^{-1}
        \boldsymbol\Sigma_s\mathbf e_{m,\ell}^{\rho}
    \right\|_2.
    \label{eq:rte_defect_expansion}
\end{equation}
To avoid transport sweeps, we use the coercivity of the
directional transport operators to enclose the unknown angular
average in a computable ellipsoid.

Let $\operatorname{sym}(\mathbf X):=(\mathbf X+\mathbf X^T)/2$, and define $\|\mathbf z\|_{\mathbf B}:=(\mathbf z^T\mathbf B\mathbf z)^{1/2}$ for any symmetric positive definite matrix $\mathbf B$. We use $\succeq$ and $\succ$ to denote the positive semidefinite and positive definite orderings, respectively.

Under homogeneous inflow conditions, the upwind DG discretization gives $\operatorname{sym}(\mathbf D_j)\succeq 0$. Let $\mathbf M_h$ denote the spatial mass matrix. If $\sigma_t(\mathbf x)\geq\sigma_{t,\min}>0$, then $\boldsymbol\Sigma_t\succeq\sigma_{t,\min}\mathbf M_h\succ0$. For each parameter $\mu$, choose any computable lower bound $0<s_\mu\leq\lambda_{\min}(\boldsymbol\Sigma_t)$. We then have
\begin{equation}
\operatorname{sym}(\mathbf L_j)
\succeq\boldsymbol\Sigma_t
\succeq s_\mu\mathbf I\succ0.
\label{eq:collision_coercivity}
\end{equation}
One possible choice is
$s_\mu=\sigma_{t,\min}\lambda_{\min}(\mathbf M_h)$,
which reduces to $s_\mu=\sigma_{t,\min}$ for an
$L^2$-orthonormal spatial basis.
In practice, a lower bound can also be obtained efficiently
from the entries of $\boldsymbol{\Sigma}_t$ using the
Gershgorin circle theorem~\cite{gerschgorin1931},
without computing any eigenvalues.
Whenever positive, this bound can be used as $s_\mu$.

\begin{lem}[Weighted enclosure of directional transport solutions]
\label{lem:collision_enclosure}
Suppose that $\operatorname{sym}(\mathbf L_j)\succeq\boldsymbol\Sigma_t
\succ0$ for $j=1,\ldots,N_{\upsilon}$. For any isotropic source
$\mathbf g\in\mathbb R^{N_h}$, define the directional solutions and the
enclosure center by
\begin{equation}
    \boldsymbol\psi_j:=\mathbf L_j^{-1}\mathbf g,
    \qquad
    \mathbf h:=\tfrac12\boldsymbol\Sigma_t^{-1}\mathbf g.
    \label{eq:collision_enclosure_quantities}
\end{equation}
Then, all directional solutions lie in the same ellipsoid,
\begin{equation}
    \|\boldsymbol\psi_j-\mathbf h\|_{\boldsymbol\Sigma_t}
    \leq\|\mathbf h\|_{\boldsymbol\Sigma_t},
    \qquad j=1,\ldots,N_{\upsilon}.
    \label{eq:directional_enclosure}
\end{equation}
Moreover, if $\omega_j\geq0$ and
$\sum_{j=1}^{N_{\upsilon}}\omega_j=1$, their angular average satisfies
\begin{equation}
    \left\|\sum_{j=1}^{N_{\upsilon}}\omega_j\boldsymbol\psi_j-\mathbf h
    \right\|_{\boldsymbol\Sigma_t}
    \leq\|\mathbf h\|_{\boldsymbol\Sigma_t}.
    \label{eq:averaged_enclosure}
\end{equation}
\end{lem}

\begin{proof}
Since $\operatorname{sym}(\mathbf L_j)\succeq\boldsymbol\Sigma_t
\succ0$ and $\mathbf L_j\boldsymbol\psi_j=\mathbf g$, we have
\begin{equation}
    \|\boldsymbol\psi_j\|_{\boldsymbol\Sigma_t}^2
    \leq\boldsymbol\psi_j^T\operatorname{sym}(\mathbf L_j)\boldsymbol\psi_j
    =\boldsymbol\psi_j^T\mathbf g
    =2\boldsymbol\psi_j^T\boldsymbol\Sigma_t\mathbf h.
\end{equation}
Completing the square yields
\begin{equation}
    \|\boldsymbol\psi_j-\mathbf h\|_{\boldsymbol\Sigma_t}^2
    =\|\boldsymbol\psi_j\|_{\boldsymbol\Sigma_t}^2
    -2\boldsymbol\psi_j^T\boldsymbol\Sigma_t\mathbf h
    +\|\mathbf h\|_{\boldsymbol\Sigma_t}^2
    \leq\|\mathbf h\|_{\boldsymbol\Sigma_t}^2,
\end{equation}
which proves~\eqref{eq:directional_enclosure}.
Since $\omega_j\geq0$ and $\sum_{j=1}^{N_{\upsilon}}\omega_j=1$,
the triangle inequality gives
\begin{equation}
    \left\|\sum_{j=1}^{N_{\upsilon}}\omega_j\boldsymbol\psi_j-\mathbf h
    \right\|_{\boldsymbol\Sigma_t}
    \leq\sum_{j=1}^{N_{\upsilon}}\omega_j
    \|\boldsymbol\psi_j-\mathbf h\|_{\boldsymbol\Sigma_t}
    \leq\sum_{j=1}^{N_{\upsilon}}\omega_j
    \|\mathbf h\|_{\boldsymbol\Sigma_t}
    =\|\mathbf h\|_{\boldsymbol\Sigma_t},
\end{equation}
which proves~\eqref{eq:averaged_enclosure}.
\end{proof}

Applying Lemma~$\ref{lem:collision_enclosure}$ with $\mathbf g=\boldsymbol\Sigma_s\mathbf e_{m,\ell}^{\rho}$ shows that the angular average in \eqref{eq:rte_defect_expansion} lies in an ellipsoid centered at $\mathbf h=\tfrac12\boldsymbol\Sigma_t^{-1}\boldsymbol\Sigma_s\mathbf e_{m,\ell}^{\rho}$ with weighted radius $\|\mathbf h\|_{\boldsymbol\Sigma_t}$. Thus, a single solve with the block-diagonal total cross-section matrix $\boldsymbol\Sigma_t$ determines both the center and the radius, regardless of the number of angular directions.

\textbf{Sweep-free defect estimation.}
By \eqref{eq:rte_defect_expansion}, the defect norm is the Euclidean distance between $\mathbf e_{m,\ell}^{\rho}$ and the unknown angular average. To relate the Euclidean and weighted norms, we use \eqref{eq:collision_coercivity} to obtain
\begin{equation}
    \|\mathbf x\|_2^2
    \leq\frac{\|\mathbf x\|_{\boldsymbol\Sigma_t}^2}{s_\mu},
    \qquad \mathbf x\in\mathbb R^{N_h}.
    \label{eq:collision_spectral_bound}
\end{equation}

\begin{thm}[Sweep-free defect bound]
\label{thm:rte_defect_bound}
Suppose that $\widetilde{\mathbf A}$ and the reduced Galerkin matrix are nonsingular and that \eqref{eq:collision_coercivity} holds. Assume $\omega_j\geq0$ and $\sum_{j=1}^{N_{\upsilon}}\omega_j=1$. Let
\begin{equation}
    \mathbf h:=\tfrac12\boldsymbol\Sigma_t^{-1}
    \boldsymbol\Sigma_s\mathbf e_{m,\ell}^{\rho}.
    \label{eq:rte_bound_quantities}
\end{equation}
Then the preconditioning defect satisfies
\begin{equation}
    \begin{aligned}
        \|\boldsymbol\varepsilon_{m,\ell}\|_2
        \leq\Delta_{m,\ell}
        :=\Bigg(
        &\|\mathbf e_{m,\ell}^{\rho}-\mathbf h\|_2^2
        +2\|\mathbf h\|_{\boldsymbol\Sigma_t}
        \|\mathbf e_{m,\ell}^{\rho}-\mathbf h\|_{\boldsymbol\Sigma_t^{-1}}
+\frac{\|\mathbf h\|_{\boldsymbol\Sigma_t}^2}
        {s_\mu}
        \Bigg)^{1/2}.
    \end{aligned}
    \label{eq:rte_defect_bound}
\end{equation}
Once $\boldsymbol\eta_m$ is available, evaluating $\Delta_{m,\ell}$
requires no additional transport sweeps.
\end{thm}

\begin{proof}
For brevity, we suppress the subscripts $m,\ell$.
Let $\mathbf y=\sum_{j=1}^{N_{\upsilon}}\omega_j\mathbf L_j^{-1}
\boldsymbol\Sigma_s\mathbf e^\rho$ denote the angular average
in~\eqref{eq:rte_defect_expansion}.
By Lemma~\ref{lem:collision_enclosure}, we have
\begin{equation}
    \|\mathbf y-\mathbf h\|_{\boldsymbol\Sigma_t}
    \leq\|\mathbf h\|_{\boldsymbol\Sigma_t}.
\end{equation}
Then, expanding the squared defect norm about the center $\mathbf h$ gives
\begin{equation}
    \begin{aligned}
        \|\boldsymbol\varepsilon\|_2^2
        &=\|\mathbf e^\rho-\mathbf y\|_2^2=\|\mathbf e^\rho-\mathbf h\|_2^2
        -2(\mathbf e^\rho-\mathbf h)^T(\mathbf y-\mathbf h)
        +\|\mathbf y-\mathbf h\|_2^2.
    \end{aligned}
    \label{eq:rte_defect_squared_expansion}
\end{equation}
The weighted Cauchy--Schwarz inequality gives
\begin{equation}
        |(\mathbf e^\rho-\mathbf h)^T(\mathbf y-\mathbf h)|
        \leq\|\mathbf e^\rho-\mathbf h\|_{\boldsymbol\Sigma_t^{-1}}
        \|\mathbf y-\mathbf h\|_{\boldsymbol\Sigma_t}\leq\|\mathbf e^\rho-\mathbf h\|_{\boldsymbol\Sigma_t^{-1}}
        \|\mathbf h\|_{\boldsymbol\Sigma_t}.
\end{equation}
Moreover, by~\eqref{eq:collision_spectral_bound},
\begin{equation}
    \|\mathbf y-\mathbf h\|_2^2
    \leq\frac{\|\mathbf y-\mathbf h\|_{\boldsymbol\Sigma_t}^2}
    {s_\mu}
    \leq\frac{\|\mathbf h\|_{\boldsymbol\Sigma_t}^2}
    {s_\mu}.
    \end{equation}
Substituting these two estimates into~\eqref{eq:rte_defect_squared_expansion},
we obtain
\begin{equation}
    \|\boldsymbol\varepsilon\|_2^2
    \leq\|\mathbf e^\rho-\mathbf h\|_2^2
    +2\|\mathbf e^\rho-\mathbf h\|_{\boldsymbol\Sigma_t^{-1}}
    \|\mathbf h\|_{\boldsymbol\Sigma_t}
    +\frac{\|\mathbf h\|_{\boldsymbol\Sigma_t}^2}{s_\mu}
    =\Delta^2.
    \qedhere
\end{equation}
\end{proof}

To see why the bound \eqref{eq:rte_defect_bound} is inexpensive to evaluate, recall that the exact inverse action $\boldsymbol\eta_m$ is already available during offline training. For each candidate rank $\ell$, we solve the reduced system \eqref{eq:reduced_galerkin_system} and use the angularly averaged basis to compute $\mathbf e_{m,\ell}^{\rho}$ via \eqref{eq:density_correction_error}. In addition to the solve for the ellipsoid center $\mathbf h$, evaluating the bound requires only one more solve with $\boldsymbol\Sigma_t$. The two weighted norms are computed as follows:
\begin{equation}
\begin{aligned}
\boldsymbol\Sigma_t\mathbf h
&=\tfrac12\boldsymbol\Sigma_s\mathbf e_{m,\ell}^{\rho}
&&\Longrightarrow\quad
\|\mathbf h\|_{\boldsymbol\Sigma_t}^2
=\tfrac12\mathbf h^T\boldsymbol\Sigma_s\mathbf e_{m,\ell}^{\rho},\\
\boldsymbol\Sigma_t\mathbf z
&=\mathbf e_{m,\ell}^{\rho}-\mathbf h
&&\Longrightarrow\quad
\|\mathbf e_{m,\ell}^{\rho}-\mathbf h\|_{\boldsymbol\Sigma_t^{-1}}^2
=(\mathbf e_{m,\ell}^{\rho}-\mathbf h)^T\mathbf z.
\end{aligned}
\end{equation}
Since $\boldsymbol\Sigma_t$ is block diagonal in the DG discretization, both solves reduce to small, independent elementwise systems. Their cost is independent of the number of angular directions, and neither requires transport sweeps.

\textbf{Application to adaptive truncation.}
Replacing the defect norm in \eqref{eq:adaptive_indicator}
with the sweep-free bound $\Delta_{m,\ell}(\boldsymbol\mu)$
from Theorem~\ref{thm:rte_defect_bound} gives the sufficient
acceptance criterion
\begin{equation}
    \max_{\boldsymbol\mu\in\mathscr P_m}
    \frac{
        \|\mathbf r_{m-1}^{\mathrm{FF}}(\boldsymbol\mu)\|_2
    }{
        \|\mathbf r_{m-1}^{\mathrm{FG}}(\boldsymbol\mu)\|_2
    }
    \Delta_{m,\ell}(\boldsymbol\mu)
    \leq \tau_{\mathrm{rel},m},
    \qquad m\geq 1.
    \label{eq:rte_adaptive_acceptance}
\end{equation}
By Corollary~\ref{cor:rom_accuracy}, this criterion guarantees the prescribed one-step residual reduction for all active training parameters without requiring additional transport sweeps during basis selection.

\begin{rem}[Comparison with the triangle inequality]
Suppressing the subscripts $m,\ell$, we obtain the following bound from the triangle inequality and \eqref{eq:collision_spectral_bound}
\[
\|\boldsymbol\varepsilon\|_2
\leq B:=\|\mathbf e^\rho-\mathbf h\|_2
+\frac{\|\mathbf h\|_{\boldsymbol\Sigma_t}}{\sqrt{\sigma_{t,\min}}}.
\]
While $B$ requires only one solve with $\boldsymbol\Sigma_t$, the proposed bound $\Delta$ uses a second solve to obtain a potentially sharper estimate by accounting for spatial variations in the total cross section. Since $\boldsymbol\Sigma_t^{-1}\preceq\sigma_{t,\min}^{-1}\mathbf I$,
\[
B^2-\Delta^2
=2\|\mathbf h\|_{\boldsymbol\Sigma_t}
\left(
\frac{\|\mathbf e^\rho-\mathbf h\|_2}{\sqrt{\sigma_{t,\min}}}
-\|\mathbf e^\rho-\mathbf h\|_{\boldsymbol\Sigma_t^{-1}}
\right)\geq0.
\]
Thus, $\Delta$ is always at least as sharp as $B$, at the cost of one additional block diagonal solve. If $\boldsymbol\Sigma_t=s_\mu\mathbf I$, the two bounds coincide and the second solve can be omitted. This holds, for example, for an $L^2$-orthonormal spatial basis with constant $\sigma_t$ and $s_\mu=\sigma_t$.
\end{rem}

\begin{rem}[Applicability to other spatial discretizations]
The sweep-free defect estimator relies on the coercivity bound \eqref{eq:collision_coercivity} and can therefore be extended to other spatial discretizations satisfying a similar bound. Examples include the diamond difference~\cite{sanchez1982review}
and weighted diamond difference~\cite{azmy2000acceleration}
schemes with fixed outgoing weights in $[1/2,1]$ on conforming Cartesian meshes, for which the discrete streaming operator is positive semidefinite in the cell-volume-weighted inner product under homogeneous inflow conditions. A similar energy estimate holds for the step characteristics scheme~\cite{lecot1986numerical} with piecewise constant sources and cross sections and constant incoming data on each face, due to the $L^2$ contractivity of exact cell and outgoing-face averaging.
\end{rem}

\section{Extension to and Analysis of MSRB-FCG \label{sec:extention_fcg}}
We extend the trajectory-aware MSRB framework and its convergence-based accuracy control to flexible conjugate gradients
(FCG) \cite{notay2000flexible} for parametric SPD systems. Unlike MSRB-FGMRES, MSRB-FCG directly approximates the current error using Galerkin ROMs without a preliminary fine-level correction.

We first present the MSRB-FCG algorithm in Sec.~\ref{sec:fcg_algorithm} and then relate the ROM projection error to one-step energy-error reduction in both full and truncated FCG (Sec.~\ref{sec:fcg_bound_strategy}). In Sec.~\ref{sec:adaptive_selection_FCG}, we use this analysis to adaptively select SVD tolerances and develop an incremental Cholesky strategy to reduce the offline cost of basis selection and reduced-operator assembly.

\subsection{Construction of MSRB-FCG Preconditioners
\label{sec:fcg_algorithm}}

Since MSRB employs iteration-dependent ROM preconditioners, the standard preconditioned conjugate gradient (PCG) recurrence may fail to preserve $\mathbf A_{\boldsymbol\mu}$-conjugacy. We therefore use FCG \cite{notay2000flexible}, which orthogonalizes the preconditioned residual against a set of previous search directions in the $\mathbf A_{\boldsymbol\mu}$-inner product. Full FCG retains all previous directions, while truncated FCG($t$)
retains only the most recent $t$ directions to reduce storage and orthogonalization costs. In particular, FCG($1$) is
algebraically equivalent to the inexact preconditioned conjugate gradient (IPCG) method \cite{golub1999inexact} in exact arithmetic. The FCG algorithm is given in Appendix~\ref{sec:FCG_Algorithm}.

\textbf{Pure Galerkin ROM preconditioning.}
As in MSRB-FGMRES, we seek to approximate the action of the exact inverse. At the $m$-th iteration of FCG, this corresponds to approximating the current error
$\mathbf e_m:=\mathbf u^*-\mathbf u_m
=\mathbf A_{\boldsymbol\mu}^{-1}\mathbf r_m$,
where $\mathbf u^*$ is the exact solution.
Thus, exact inverse preconditioning yields one-step convergence in exact arithmetic. Motivated by this, we project the error equation
$\mathbf A_{\boldsymbol\mu}\mathbf e_m=\mathbf r_m$
onto an iteration-dependent reduced space
$\operatorname{range}(\mathbf W_{m,l_m})$.
The resulting Galerkin correction
$\mathbf w_m=\mathbf W_{m,l_m}\mathbf c_m$ satisfies
\begin{equation}
    \mathbf W_{m,l_m}^T\mathbf A_{\boldsymbol\mu}
    \mathbf W_{m,l_m}\mathbf c_m
    =\mathbf W_{m,l_m}^T\mathbf r_m.
\end{equation}
Equivalently,
$\mathbf w_m=\mathbf M_{\mathrm{ROM},m}^{-1}\mathbf r_m$,
with
\begin{equation}
    \mathbf M_{\mathrm{ROM},m}^{-1}
    :=
    \mathbf W_{m,l_m}
    \left(\mathbf W_{m,l_m}^T
    \mathbf A_{\boldsymbol\mu}\mathbf W_{m,l_m}\right)^{-1}
    \mathbf W_{m,l_m}^T.
    \label{eq:fcg_rom_preconditioner}
\end{equation}

To explain why we omit the preliminary fine-level correction used in MSRB-FGMRES, consider the two-level multiplicative formulation \cite{santo2018multi} with the same reduced space and fine-level correction $\mathbf s_m=\mathbf P_{\mathrm{fine}}^{-1}\mathbf r_m$. The resulting correction is
\begin{equation}
\mathbf w_m^{\mathrm{two}}
=\mathbf w_m+
\underbrace{\left(\mathbf I-\mathbf M_{\mathrm{ROM},m}^{-1}
\mathbf A_{\boldsymbol\mu}\right)\mathbf s_m}_{\mathbf v_m}.
\end{equation}
Although $\mathbf v_m$ is $\mathbf A_{\boldsymbol\mu}$-orthogonal to the reduced space, adding it does not necessarily improve the energy-norm approximation. Indeed,
\begin{equation}
\|\mathbf e_m-\mathbf w_m^{\mathrm{two}}\|_{\mathbf A_{\boldsymbol\mu}}^2
=
\|\mathbf e_m-\mathbf w_m\|_{\mathbf A_{\boldsymbol\mu}}^2
-2(\mathbf e_m-\mathbf w_m,\mathbf v_m)_{\mathbf A_{\boldsymbol\mu}}
+\|\mathbf v_m\|_{\mathbf A_{\boldsymbol\mu}}^2 .
\end{equation}
Thus, the two-level correction strictly reduces the energy error if and only if
$2(\mathbf e_m-\mathbf w_m,\mathbf v_m)_{\mathbf A_{\boldsymbol\mu}}
>\|\mathbf v_m\|_{\mathbf A_{\boldsymbol\mu}}^2$,
which is not guaranteed by Galerkin orthogonality. We therefore retain the pure Galerkin formulation for its lower cost and its energy-norm optimality within the reduced space.

\textbf{Offline construction of MSRB-FCG.}
Given a training set $\mathscr P_{\mathrm{train}}$, we compute
reference solutions $\mathbf u^*(\boldsymbol\mu)$ using standard CG
and initialize the FCG training trajectories with prescribed initial
guesses. At the $m$-th level, we first form the normalized error snapshot matrix
\begin{equation}
\bar{\mathbf C}_m
:=\left[\widehat{\mathbf e}_m(\boldsymbol\mu)\right]_{\boldsymbol\mu\in\mathscr P_m}
\in\mathbb R^{N_h\times N_m},
\label{eq:fcg_snapshot}
\end{equation}
where $N_m=|\mathscr P_m|$ is the number of active training parameters. We normalize nonzero errors by their Euclidean norms and leave zero errors unchanged.

We then construct $\mathbf W_{m,\ell_m}$ following \eqref{eq:pod_truncation_strategy} and assemble the corresponding reduced operators. For each active parameter, we next perform one FCG iteration using \eqref{eq:fcg_rom_preconditioner} to obtain $\mathbf u_{m+1}$ and form the next-level error snapshot $\mathbf e_{m+1}=\mathbf u^*-\mathbf u_{m+1}$. Converged samples and those with zero ROM corrections are excluded from $\mathscr P_{m+1}$. This process (Algorithm~\ref{alg:tar_fcg_offline}) continues for up to $N_w$ levels or until the active set becomes empty.

\textbf{Online preconditioning of MSRB-FCG.}
For a new parameter $\boldsymbol\mu$, we apply FCG (Algorithm~\ref{alg:fcg}) with the ROM preconditioners \eqref{eq:fcg_rom_preconditioner} for up to $N_w$ iterations, assembling each reduced system using the corresponding offline basis and reduced operators. Once the available ROM levels are exhausted or the ROM correction vanishes before convergence, we switch permanently to a conventional preconditioner $\mathbf M_{\mathrm C}^{-1}$. We use the same orthogonalization memory $t$ offline and online to maintain trajectory consistency.

\begin{algorithm}[ht]
\caption{Offline construction of MSRB-FCG.}
\label{alg:tar_fcg_offline}
\normalsize
\begin{algorithmic}[1]

\State \textbf{Given:} Training set $\mathscr P_{\mathrm{train}}$,
reference solutions $\{\bu^*(\bmu_j)\}$, initial guesses
$\{\bu_0(\bmu_j)\}$, SVD tolerance $\varepsilon_{\mathrm{svd}}$,
orthogonalization memory $t$, and maximum number of ROM levels $N_w$.
\Statex Compute the initial residuals and initialize the active set
$\mathscr P_0$.

\For{$m=0,\ldots,N_w-1$}

    \State \textbf{If} $\mathscr P_m=\varnothing$,
    \textbf{break}.

    \State \textbf{Construct error snapshots:}
    Form $\bar{\BC}_m$ according to \eqref{eq:fcg_snapshot}.

    \State \textbf{Construct the ROM:}
    Obtain $\mathbf W_{m,l_m}$ using $\varepsilon_{\mathrm{svd}}$
    and assemble the reduced operators.

    \State Set $\mathscr P_{m+1}=\mathscr P_m$.

    \For{$\bmu_j\in\mathscr P_m$}

        \State \textbf{Apply ROM preconditioner}~\eqref{eq:fcg_rom_preconditioner}:
        $\bw_{m,j}=\mathbf M_{\mathrm{ROM},m}^{-1}(\bmu_j)\br_{m,j}$.

        \State \textbf{If} $\bw_{m,j}=\mathbf 0$,
        remove $\bmu_j$ from $\mathscr P_{m+1}$ and
        \textbf{continue}.

        \State \textbf{Update search direction:}
        \Statex \hspace*{\dimexpr\algorithmicindent*3\relax}
        $\displaystyle
        \bd_{m,j}=\bw_{m,j}
        -\sum_{k=\max(0,m-t)}^{m-1}
        \frac{\bw_{m,j}^T\BA_{\bmu_j}\bd_{k,j}}
        {\bd_{k,j}^T\BA_{\bmu_j}\bd_{k,j}}
        \bd_{k,j}$.

        \State \textbf{Compute step length:}
        $\displaystyle
        \alpha_{m,j}=
        \frac{\bd_{m,j}^T\br_{m,j}}
        {\bd_{m,j}^T\BA_{\bmu_j}\bd_{m,j}}$.

        \State \textbf{Update solution and residual:}
        \Statex \hspace*{\dimexpr\algorithmicindent*3\relax}
        $\begin{aligned}
            \bu_{m+1,j}
            &=\bu_{m,j}+\alpha_{m,j}\bd_{m,j},\\
            \br_{m+1,j}
            &=\br_{m,j}-\alpha_{m,j}\BA_{\bmu_j}\bd_{m,j}.
        \end{aligned}$

        \State \textbf{If} converged,
        remove $\bmu_j$ from $\mathscr P_{m+1}$.

    \EndFor
\EndFor

\State \textbf{Return} the constructed reduced bases and operators.

\end{algorithmic}
\end{algorithm}

\subsection{One-Step Energy-Error Analysis of MSRB-FCG\label{sec:fcg_bound_strategy}}
Since the preconditioned correction $\mathbf w_m=\mathbf M_m^{-1}\mathbf r_m$ approximates the current error $\mathbf e_m=\mathbf A_{\boldsymbol\mu}^{-1}\mathbf r_m$, we measure its accuracy by the relative energy-norm error
\begin{equation}
    \bar{\varepsilon}_m
    :=
    \frac{\|\mathbf e_m-\mathbf w_m\|_{\mathbf A_\bmu}}
    {\|\mathbf e_m\|_{\mathbf A_\bmu}}.
    \label{eq:fcg_inexactness}
\end{equation}
To relate $\bar{\varepsilon}_m$ to the energy-error reduction, we first recall the local minimization property of FCG \cite{notay2000flexible}.

\begin{lem}[Local energy minimization in truncated FCG($t$)~\cite{notay2000flexible}]\label{lem:fcg_local_min}
Let $\mathbf{A}_{\boldsymbol{\mu}} \in \mathbb{R}^{n \times n}$ be SPD and define $\mathcal{I}_m := \{\max(0, m-t), \dots, m-1\}$. The retained and current search-direction subspaces are
\begin{equation}
  \mathcal{D}_{m-1}^{(t)} := \operatorname{span}\{\mathbf{d}_k : k \in \mathcal{I}_m\},
  \qquad
  \mathcal{D}_m := \operatorname{span}\{\mathbf{d}_k : k \in \mathcal{I}_m \cup \{m\}\}.
\end{equation}
If no breakdown occurs before the $m$-th iteration, then
\begin{equation}\label{eq:fcg_ortho}
  (\mathbf{e}_m, \mathbf{d}_k)_{\mathbf{A}_{\boldsymbol{\mu}}} = 0,
  \qquad
  (\mathbf{d}_m, \mathbf{d}_k)_{\mathbf{A}_{\boldsymbol{\mu}}} = 0,
  \qquad k \in \mathcal{I}_m.
\end{equation}
Moreover, if $\bd_m\neq 0$, the updated error $\mathbf{e}_{m+1} = \mathbf{e}_m - \alpha_m \mathbf{d}_m$ satisfies the local minimization property
\begin{equation}\label{eq:fcg_local_min}
  \|\mathbf{e}_{m+1}\|_{\mathbf{A}_{\boldsymbol{\mu}}}
  = \min_{\mathbf{d} \in \mathcal{D}_m} \|\mathbf{e}_m - \mathbf{d}\|_{\mathbf{A}_{\boldsymbol{\mu}}}.
\end{equation}
\end{lem}

\begin{proof}
We prove \eqref{eq:fcg_ortho} by induction.
The case $m=0$ follows immediately from  $\mathcal I_0=\emptyset$.
Assume that \eqref{eq:fcg_ortho} holds at the $m$-th iteration
and the retained directions are mutually
$\mathbf A_{\boldsymbol\mu}$-orthogonal.
For $\mathbf d_m\neq\mathbf 0$, the FCG step length gives
$(\mathbf e_{m+1},\mathbf d_m)_{\mathbf A_{\boldsymbol\mu}}=0$.
Moreover, for $k\in\mathcal I_m$,
\[
    (\mathbf e_{m+1},\mathbf d_k)_{\mathbf A_{\boldsymbol\mu}}
    =(\mathbf e_m,\mathbf d_k)_{\mathbf A_{\boldsymbol\mu}}
    -\alpha_m(\mathbf d_m,\mathbf d_k)_{\mathbf A_{\boldsymbol\mu}}
    =0.
\]
Since $\mathcal I_{m+1}\subseteq\mathcal I_m\cup\{m\}$,
the retained directions remain mutually orthogonal,
and the FCG recurrence ensures \eqref{eq:fcg_ortho}
at the $(m+1)$-th iteration. Finally, $\mathbf e_{m+1}\perp_{\mathbf A_{\boldsymbol\mu}}\mathcal D_m$
and $\alpha_m\mathbf d_m\in\mathcal D_m$ imply
\eqref{eq:fcg_local_min}.
\end{proof}

We now derive a one-step contraction bound for FCG($t$) and show how Galerkin orthogonality sharpens it to an exact identity.

For $m\geq 1$ and $\mathbf w_m\neq\mathbf 0$, let
$\theta_m^{(t)}\in[0,\pi/2]$ denote the $\mathbf A_{\boldsymbol\mu}$-angle between $\mathbf w_m$ and $\mathcal D_{m-1}^{(t)}$. Since $\mathbf w_m-\mathbf d_m$ is the $\mathbf A_{\boldsymbol\mu}$-orthogonal projection of $\mathbf w_m$ onto $\mathcal D_{m-1}^{(t)}$, we have
\begin{equation}
    \cos^2\theta_m^{(t)}
    =
    \frac{\|\mathbf w_m-\mathbf d_m\|_{\mathbf A_{\boldsymbol\mu}}^2}
    {\|\mathbf w_m\|_{\mathbf A_{\boldsymbol\mu}}^2}
    =
    1-\frac{\|\mathbf d_m\|_{\mathbf A_{\boldsymbol\mu}}^2}
    {\|\mathbf w_m\|_{\mathbf A_{\boldsymbol\mu}}^2}.
    \label{eq:energy_angle}
\end{equation}
For $m=0$, we set $\cos^2\theta_0^{(t)}=0$.

\begin{thm}[Energy-norm contraction of MSRB-FCG($t$)]\label{thm: TAR_FCG_ROM}
Let $\mathbf A_{\boldsymbol\mu}\in\mathbb R^{n\times n}$ be SPD and $\mathbf r_m\neq\mathbf 0$. Suppose that FCG($t$) is run in exact arithmetic with $t\geq 1$ and that no breakdown occurs before the $m$-th iteration.
\begin{enumerate}
  \item \emph{(General preconditioner)} If $\bar{\varepsilon}_m < 1$, then $\mathbf d_m\neq\mathbf 0$ and
  \begin{equation}\label{eq:general_bound}
    \frac{\|\mathbf{e}_{m+1}\|_{\mathbf{A}_{\boldsymbol{\mu}}}}{\|\mathbf{e}_m\|_{\mathbf{A}_{\boldsymbol{\mu}}}}
    \le \bar{\varepsilon}_m < 1,
  \end{equation}
 with equality in the upper bound if and only if $\mathbf{d}_m = \mathbf{w}_m$ and $\alpha_m = 1$.

  \item \emph{(Pure Galerkin ROM preconditioner)} Suppose that $\mathbf w_m=\mathbf M_{\mathrm{ROM},m}^{-1}
\mathbf r_m\neq\mathbf 0$. Then
\begin{equation}
    \bar{\varepsilon}_m
    =\sqrt{1-\frac{\|\mathbf w_m\|_{\mathbf A_{\boldsymbol\mu}}^2}
    {\|\mathbf e_m\|_{\mathbf A_{\boldsymbol\mu}}^2}}<1,
\end{equation}
so $\mathbf d_m\neq\mathbf 0$. Moreover, $0\leq\cos^2\theta_m^{(t)}\leq\bar{\varepsilon}_m^2<1$, $\alpha_m=(1-\cos^2\theta_m^{(t)})^{-1}\geq1$, and
\begin{equation}\label{eq:exact_identity}
    \frac{\|\mathbf e_{m+1}\|_{\mathbf A_{\boldsymbol\mu}}^2}
    {\|\mathbf e_m\|_{\mathbf A_{\boldsymbol\mu}}^2}
    =
    \frac{\bar{\varepsilon}_m^2-\cos^2\theta_m^{(t)}}
    {1-\cos^2\theta_m^{(t)}}
    \leq\bar{\varepsilon}_m^2<1,
\end{equation}
with equality in the upper bound if and only if $\cos\theta_m^{(t)}=0$, or equivalently, $\mathbf d_m=\mathbf w_m$.
\end{enumerate}
\end{thm}

\begin{proof}
\begin{enumerate}
  \item  By construction, $\mathbf w_m-\mathbf d_m\in\mathcal D_{m-1}^{(t)}$.
If $\mathbf d_m=\mathbf 0$, then
$\mathbf w_m\in\mathcal D_{m-1}^{(t)}$, and \eqref{eq:fcg_ortho} gives
\begin{equation}
    \|\mathbf e_m-\mathbf w_m\|_{\mathbf A_{\boldsymbol\mu}}^2
    =\|\mathbf e_m\|_{\mathbf A_{\boldsymbol\mu}}^2
    +\|\mathbf w_m\|_{\mathbf A_{\boldsymbol\mu}}^2,
\end{equation}
contradicting $\bar{\varepsilon}_m<1$.
Thus, $\mathbf d_m\neq\mathbf 0$, and
$\mathbf e_{m+1}\perp_{\mathbf A_{\boldsymbol\mu}}\mathcal D_m$
by Lemma~\ref{lem:fcg_local_min}.
Therefore, the three terms in the decomposition
\begin{equation}
    \mathbf e_m-\mathbf w_m
    =\mathbf e_{m+1}+(\alpha_m-1)\mathbf d_m
    +(\mathbf d_m-\mathbf w_m)
\end{equation}
are mutually $\mathbf A_{\boldsymbol\mu}$-orthogonal, giving
\begin{equation}
    \|\mathbf e_m-\mathbf w_m\|_{\mathbf A_{\boldsymbol\mu}}^2
    =\|\mathbf e_{m+1}\|_{\mathbf A_{\boldsymbol\mu}}^2
    +(\alpha_m-1)^2\|\mathbf d_m\|_{\mathbf A_{\boldsymbol\mu}}^2
    +\|\mathbf d_m-\mathbf w_m\|_{\mathbf A_{\boldsymbol\mu}}^2.
\end{equation}
Dividing by $\|\mathbf e_m\|_{\mathbf A_{\boldsymbol\mu}}^2$ and taking square roots gives \eqref{eq:general_bound}, with equality if and only if $\alpha_m=1$ and $\mathbf d_m=\mathbf w_m$.

  \item By Galerkin orthogonality,
$(\mathbf e_m-\mathbf w_m,\mathbf w_m)_{\mathbf A_{\boldsymbol\mu}}=0$,
which yields
\begin{equation}
    (\mathbf e_m,\mathbf w_m)_{\mathbf A_{\boldsymbol\mu}}
    =\|\mathbf w_m\|_{\mathbf A_{\boldsymbol\mu}}^2,
    \qquad
    \bar{\varepsilon}_m^2
    =1-\frac{\|\mathbf w_m\|_{\mathbf A_{\boldsymbol\mu}}^2}
    {\|\mathbf e_m\|_{\mathbf A_{\boldsymbol\mu}}^2}.
\end{equation}
Since $\mathbf w_m\neq\mathbf 0$, we have $\bar{\varepsilon}_m<1$,
and part~1 gives $\mathbf d_m\neq\mathbf 0$.
Moreover, \eqref{eq:fcg_ortho} implies
\begin{equation}
    (\mathbf e_m,\mathbf d_m)_{\mathbf A_{\boldsymbol\mu}}
    =(\mathbf e_m,\mathbf w_m)_{\mathbf A_{\boldsymbol\mu}}
    =\|\mathbf w_m\|_{\mathbf A_{\boldsymbol\mu}}^2.
\end{equation}
Combining this identity with \eqref{eq:energy_angle}
gives the FCG step length
\begin{equation}
    \alpha_m
    =
    \frac{(\mathbf e_m,\mathbf d_m)_{\mathbf A_{\boldsymbol\mu}}}
    {\|\mathbf d_m\|_{\mathbf A_{\boldsymbol\mu}}^2}
    =
    \frac{1}{1-\cos^2\theta_m^{(t)}}\geq 1.
\end{equation}
Using the error update $\mathbf e_{m+1}=\mathbf e_m-\alpha_m\mathbf d_m$
and the orthogonality
$(\mathbf e_{m+1},\mathbf d_m)_{\mathbf A_{\boldsymbol\mu}}=0$,
we obtain
\begin{equation}
\begin{aligned}
    \frac{\|\mathbf e_{m+1}\|_{\mathbf A_{\boldsymbol\mu}}^2}
    {\|\mathbf e_m\|_{\mathbf A_{\boldsymbol\mu}}^2}
    &=
    1-\frac{\alpha_m^2\|\mathbf d_m\|_{\mathbf A_{\boldsymbol\mu}}^2}
    {\|\mathbf e_m\|_{\mathbf A_{\boldsymbol\mu}}^2}
    =
    1-\frac{\|\mathbf w_m\|_{\mathbf A_{\boldsymbol\mu}}^2}
    {\|\mathbf e_m\|_{\mathbf A_{\boldsymbol\mu}}^2
    (1-\cos^2\theta_m^{(t)})}\\
    &=
    1-\frac{1-\bar{\varepsilon}_m^2}{1-\cos^2\theta_m^{(t)}}
    =
    \frac{\bar{\varepsilon}_m^2-\cos^2\theta_m^{(t)}}
    {1-\cos^2\theta_m^{(t)}}.
\end{aligned}
\end{equation}
Since the left-hand side is nonnegative and
$1-\cos^2\theta_m^{(t)}>0$, we have
$0\leq\cos^2\theta_m^{(t)}\leq\bar{\varepsilon}_m^2<1$.
The upper bound follows from part 1, with equality precisely when $\cos\theta_m^{(t)}=0$, equivalently, $\mathbf d_m=\mathbf w_m$ and $\alpha_m=1$.\qedhere
\end{enumerate}
\end{proof}

\textbf{Theoretical implications.} While the local minimization property of FCG is well known, Theorem~\ref{thm: TAR_FCG_ROM} exploits Galerkin orthogonality to quantify how ROM accuracy and FCG orthogonalization jointly determine one-step energy-error reduction. This result has two implications: 
\begin{itemize}
\item \textit{Guidance for offline ROM construction:} The relative ROM error $\bar{\varepsilon}_m$ bounds the one-step FCG contraction factor and is inexpensive to evaluate offline via Galerkin orthogonality. It thus guides POD rank selection at each level, as described in Section~\ref{sec:adaptive_selection_FCG}.

  \item \textit{Quantification of orthogonalization gain:}
    Since $\mathbf{e}_m\perp_{\mathbf{A}_{\boldsymbol{\mu}}}\mathcal{D}_{m-1}^{(t)}$,
any component of $\mathbf{w}_m$ in $\mathcal{D}_{m-1}^{(t)}$ is purely
approximation error. Orthogonalization removes this component and rescales
the step size to $\alpha_m=(1-\cos^2\theta_m^{(t)})^{-1}\geq 1$.
Consequently, \eqref{eq:exact_identity} guarantees a strict reduction over the
direct update $\mathbf{u}_m+\mathbf{w}_m$ whenever $\cos\theta_m^{(t)}>0$.
For fixed $\bar{\varepsilon}_m$, this gain can increase with $\cos^2\theta_m^{(t)}$.
\end{itemize}

\begin{rem}[Applicability to IPCG]
\label{rem:ipcg_equivalence}
Given the same initial guess and the same preconditioned residuals at each iteration, $\mathrm{FCG}(1)$ and IPCG~\cite{golub1999inexact} are algebraically equivalent in exact arithmetic, up to an index shift, provided no breakdown occurs \cite{notay2000flexible}. Thus, Theorem~\ref{thm: TAR_FCG_ROM} also applies to IPCG.
\end{rem}

By Theorem~\ref{thm: TAR_FCG_ROM}, the relative ROM error bounds the one-step energy-error contraction factor for both FCG and IPCG during ROM preconditioning. After switching to a conventional preconditioner, the general bound \eqref{eq:general_bound} remains valid whenever $\bar{\varepsilon}_m<1$. We next use the ROM error bound to guide adaptive SVD tolerance selection.

\subsection{Accuracy-Guided ROM Construction for MSRB-FCG \label{sec:adaptive_selection_FCG}}

Although \eqref{eq:exact_identity} gives the exact one-step contraction factor, in practice we use its upper bound $\bar{\varepsilon}_m$ to guide SVD tolerance selection, thereby avoiding repeated evaluation of the angle term. During offline basis construction, we still use Algorithm~\ref{alg:adaptive_svd_tolerance} to adaptively select the SVD tolerance at each level. For a candidate basis $\mathbf W_{m,\ell}$, we define the MSRB-FCG accuracy indicator as
\begin{equation}
   \mathcal R_{m,\ell}(\boldsymbol\mu)
    =\bar{\varepsilon}_{m,\ell}(\boldsymbol\mu)
    =
    \left(
        1-\frac{\|\mathbf w_{m,\ell}(\boldsymbol\mu)\|_{\mathbf A_{\boldsymbol\mu}}^2}
        {\|\mathbf e_m(\boldsymbol\mu)\|_{\mathbf A_{\boldsymbol\mu}}^2}
    \right)^{1/2},
    \label{eq:predict_fcg}
\end{equation}
where $\mathbf w_{m,\ell}(\boldsymbol\mu)$ is the Galerkin correction. We test each candidate basis on a fixed subset $\mathscr P_{\mathrm{eva},m}\subseteq\mathscr P_m$ and accept it if $
\max_{\boldsymbol\mu\in\mathscr P_{\mathrm{eva},m}}
\mathcal R_{m,\ell}(\boldsymbol\mu)
\leq\tau_{\mathrm{rel},m}$. Otherwise, we tighten the SVD truncation tolerance by setting $\varepsilon_{\mathrm{svd},m}\leftarrow\alpha_{\mathrm{svd}}\varepsilon_{\mathrm{svd},m}$ with $0<\alpha_{\mathrm{svd}}<1$.
By Theorem~\ref{thm: TAR_FCG_ROM}, this criterion guarantees the prescribed one-step energy-error reduction for the evaluated training trajectories.

As Algorithm~\ref{alg:adaptive_svd_tolerance} tightens the SVD tolerance, evaluating \eqref{eq:predict_fcg} directly requires a reduced Galerkin solve in each successive nested POD space for every evaluation parameter. To reduce this computational overhead, we exploit Galerkin orthogonality to avoid reconstructing the ROM correction and reuse Cholesky factors across nested POD spaces.

\begin{cor}[Cholesky-based evaluation of the relative ROM approximation error]
\label{cor:cholesky_rom_error}
Fix an offline iteration $m$ and an evaluation parameter $\boldsymbol\mu$ with $\mathbf e_m\neq\mathbf 0$. For a full-column-rank candidate basis $\mathbf W_{m,\ell}$, define
\begin{equation}
    \mathbf G_\ell
    =\mathbf W_{m,\ell}^T\mathbf A_{\boldsymbol\mu}\mathbf W_{m,\ell}
    =\mathbf L_\ell\mathbf L_\ell^T,
    \qquad
    \mathbf g_\ell=\mathbf W_{m,\ell}^T\mathbf r_m,
    \qquad
    \mathbf y_\ell=\mathbf L_\ell^{-1}\mathbf g_\ell,
\end{equation}
where $\mathbf L_\ell$ is the lower triangular Cholesky factor of $\mathbf G_\ell$. Then the relative ROM approximation error associated with the Galerkin correction
$\mathbf w_{m,\ell}=\mathbf W_{m,\ell}\mathbf G_\ell^{-1}\mathbf g_\ell$
satisfies
\begin{equation}
    \bar{\varepsilon}_{m,\ell}^2
    =1-\frac{\|\mathbf y_\ell\|_2^2}{\mathbf r_m^T\mathbf e_m}.
    \label{eq:cholesky_eps}
\end{equation}
\end{cor}

\begin{proof}
By Galerkin orthogonality,
$\|\mathbf e_m-\mathbf w_{m,\ell}\|_{\mathbf A_{\boldsymbol\mu}}^2
=\|\mathbf e_m\|_{\mathbf A_{\boldsymbol\mu}}^2
-\|\mathbf w_{m,\ell}\|_{\mathbf A_{\boldsymbol\mu}}^2$.
Using the definition of $\mathbf w_{m,\ell}$ and the Cholesky
factorization of $\mathbf G_\ell$, we obtain
\begin{equation}
    \|\mathbf w_{m,\ell}\|_{\mathbf A_{\boldsymbol\mu}}^2
    =\mathbf g_\ell^T\mathbf G_\ell^{-1}\mathbf g_\ell
    =\|\mathbf L_\ell^{-1}\mathbf g_\ell\|_2^2
    =\|\mathbf y_\ell\|_2^2.
\end{equation}
Substituting this identity and noting that
$\|\mathbf e_m\|_{\mathbf A_{\boldsymbol\mu}}^2
=\mathbf r_m^T\mathbf e_m$
yields \eqref{eq:cholesky_eps}.
\end{proof}

Once the reduced matrix $\mathbf G_\ell$ and projected residual $\mathbf g_\ell$ are assembled, evaluating $\bar{\varepsilon}_{m,\ell}$ requires only Cholesky factorization and forward substitution, avoiding both back substitution and reconstruction of the ROM correction. The denominator $\mathbf r_m^T\mathbf e_m$ is independent of the  rank and is computed once per evaluation parameter at each iteration. In practice, we test the equivalent condition $\|\mathbf y_\ell\|_2^2$ with $(1-\tau_{\mathrm{rel}}^2)\mathbf r_m^T\mathbf e_m$, avoiding the square root of a potentially negative value due to round-off errors.

\textbf{Incremental Cholesky evaluation.}
When tightening the SVD tolerance increases the candidate rank from $\ell$ to $\ell+s$, the nested POD bases allow us to reuse previous computations. Since the leading blocks of $\mathbf G_{\ell+s}$ and $\mathbf g_{\ell+s}$ remain unchanged, we can extend the Cholesky factorization and reuse $\mathbf y_\ell$ through the block systems
\begin{equation}
    \mathbf L_{\ell+s}
    =
    \begin{pmatrix}
        \mathbf L_\ell & \mathbf 0\\
        \mathbf B & \mathbf C
    \end{pmatrix},
    \qquad
    \mathbf L_{\ell+s}
    \begin{pmatrix}
        \mathbf y_\ell\\
        \mathbf y_{\mathrm{new}}
    \end{pmatrix}
    =
    \begin{pmatrix}
        \mathbf g_\ell\\
        \mathbf g_{\mathrm{new}}
    \end{pmatrix}.
\end{equation}
After assembling the new matrix blocks and right-hand-side entries, we compute only the additional Cholesky blocks $\mathbf B$ and $\mathbf C$ and solve $\mathbf C\mathbf y_{\mathrm{new}} = \mathbf g_{\mathrm{new}}-\mathbf B\mathbf y_\ell$. By \eqref{eq:cholesky_eps}, the squared relative ROM approximation error is then updated as
\begin{equation}
    \bar{\varepsilon}_{m,\ell+s}^2
    =
    \bar{\varepsilon}_{m,\ell}^2
    -
    \frac{\|\mathbf y_{\mathrm{new}}\|_2^2}
    {\mathbf r_m^T\mathbf e_m}.
\end{equation}
Thus, by combining Galerkin orthogonality with the nested POD structure, a full reduced Galerkin solve is only needed once after the final rank is selected.

\begin{rem}[Accuracy control based on POD tail bounds]
\label{rem:h_pod_comparison}
Alternatively, we can use the POD truncation error to control ROM accuracy. Suppose that a fixed SPD matrix $\mathbf H$ satisfies $a_{\boldsymbol\mu}\mathbf H\preceq\mathbf A_{\boldsymbol\mu}
\preceq b_{\boldsymbol\mu}\mathbf H$, with
$a_{\boldsymbol\mu},b_{\boldsymbol\mu}>0$.
Applying $\mathbf H$-weighted POD to snapshots normalized in
the $\mathbf H$-norm yields
\begin{equation*}
    \bar{\varepsilon}_{m,\ell}(\boldsymbol\mu_i)
    \leq \sqrt{N_m\Gamma_m}\,\delta_{\mathbf H,m,\ell},
    \qquad \boldsymbol\mu_i\in\mathscr P_m,
\end{equation*}
for nonzero error snapshots, where
$\Gamma_m:=\max_{\boldsymbol\mu_i\in\mathscr P_m}
(b_{\boldsymbol\mu_i}/a_{\boldsymbol\mu_i})$ and
$\delta_{\mathbf H,m,\ell}^2:=
N_m^{-1}\sum_{q>\ell}(\sigma_q^{\mathbf H})^2$.
Thus, enforcing $\delta_{\mathbf H,m,\ell}\leq
\tau_{\mathrm{rel},m}/\sqrt{N_m\Gamma_m}$
guarantees the prescribed accuracy over the active training set. However, the factor $\sqrt{N_m\Gamma_m}$ may lead to overly
large bases due to the worst-case snapshot estimate and norm equivalence. Moreover, this approach requires spectral bounds and an $\mathbf H$-weighted SVD. We therefore use incremental Cholesky evaluation on a small evaluation set in practice.
\end{rem}

\section{Numerical Experiments \label{sec:numerical_results}}
This section assesses the proposed one-step error bounds and adaptive SVD tolerance selection strategies on parametric radiative transfer (Sec.~\ref{sec:num_fgmres}) and three-dimensional diffusion (Sec.~\ref{sec:num_fcg}) problems. Across these benchmarks, we examine bound sharpness, the trade-off between basis storage and Krylov convergence, and the resulting offline and online computational costs.

All experiments were performed in MATLAB R2026a on a 2024 MacBook Air with an Apple M3 chip and 16 GB of unified memory. The code for reproducing the numerical experiments is available in the accompanying GitHub repository.

\subsection{Adaptive MSRB-FGMRES for Parametric Radiative Transfer Problems \label{sec:num_fgmres}}

We consider the pin-cell and lattice problems for the
parametric RTE~\eqref{eq:RTE_governing}, using the discrete
scalar-flux formulation~\eqref{eq:matrix_vec_rewrite_rho} described in Sec.~\ref{sec:specific_rte_bound}.
The $Q_1$ DG spatial discretization employs an orthogonal but unnormalized tensor-product Legendre basis. We compute $s_\mu$ in~\eqref{eq:collision_coercivity}
using Gershgorin estimates.

\textbf{Comparison protocol:} We compare adaptive MSRB-FGMRES (AD-MSRB-FGMRES) against fixed-tolerance MSRB-FGMRES and right-preconditioned GMRES with diffusion synthetic acceleration (GMRES-DSA). Unless otherwise stated, AD-MSRB-FGMRES determines the SVD truncation tolerances using the sweep-free bound in Sec.~\ref{sec:specific_rte_bound}.

All methods start from a zero initial guess and use a relative Euclidean residual tolerance of $\epsilon_{\mathrm{FGMRES}}=10^{-11}$, with at most 50 iterations. For DSA, we use a fully consistent discretization \cite{Adams2002FastIM} and solve the diffusion system by CG with a V-cycle AMG preconditioner using the \texttt{iFEM} package \cite{chen2009integrated}. The CG-AMG solver for the DSA system stops when both the relative residual and the relative energy error fall below $10^{-12}$.

Over the test set $\mathscr{P}_{\mathrm{test}}$, we report the average transport sweep count and the average final $\ell^\infty$ residual:
\begin{equation}
    \bar{n}_{\mathrm{sweep}}
    =
    \frac{1}{|\mathscr{P}_{\mathrm{test}}|}
    \sum_{\bmu\in\mathscr{P}_{\mathrm{test}}}
    n_{\mathrm{sweep}}(\bmu), \qquad \bar{\mathcal{R}}_{\infty}
    =
    \frac{1}{|\mathscr{P}_{\mathrm{test}}|}
    \sum_{\bmu\in\mathscr{P}_{\mathrm{test}}}
    \left\|
        \WBA\brho_{\bmu}
        -\wbb_{\bmu}
    \right\|_{\infty},
\end{equation}
where $n_{\mathrm{sweep}}(\bmu)$ is the total number of transport sweeps performed and $\brho_{\bmu}$ denotes the converged scalar flux. Speedup is measured relative to the average GMRES-DSA runtime.

For ROM-based methods, the break-even number of online solves needed to recover the offline cost is estimated by
\begin{equation}
    N_{\mathrm{BE}}
    =
    \left\lceil
    \frac{T_{\mathrm{offline}}}
    {\bar T_{\mathrm{GMRES\text{-}DSA}}-\bar T_{\mathrm{online}}}
    \right\rceil,
    \label{eq:break_even}
\end{equation}
where $T_{\mathrm{offline}}$ includes snapshot generation and ROM construction, and $\bar T_{\mathrm{GMRES\text{-}DSA}}$ and $\bar T_{\mathrm{online}}$ are the average runtimes of GMRES-DSA and the ROM-based method, respectively.

\subsubsection{Pin-cell problem\label{sec:pin-cell}}
\begin{figure}[htbp]
    \centering
    \begin{minipage}[b]{0.270\linewidth}\centering
      \sbox{\msrbplot}{%
        \includegraphics[trim={0 -18 0 11},clip,width=\linewidth]{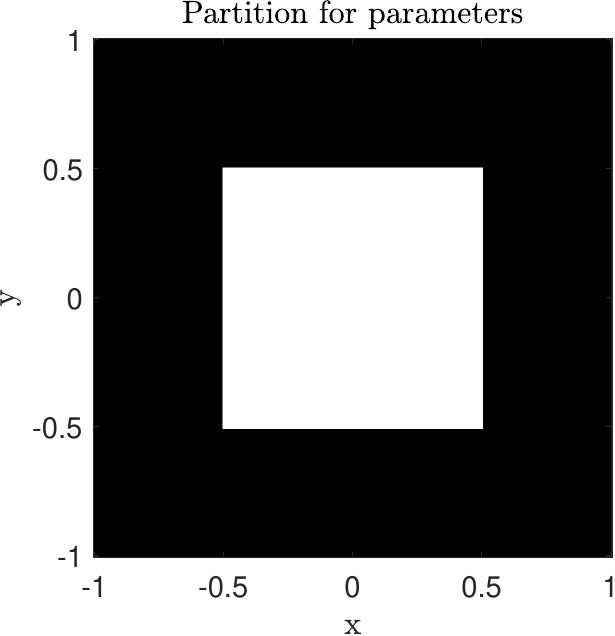}}%
      \msrbshowpanel[1.8pt]{a}%
    \end{minipage}\hfill%
    \begin{minipage}[b]{0.33\linewidth}\centering
      \sbox{\msrbplot}{%
        \includegraphics[trim={1 4 25 34},clip,width=\linewidth]{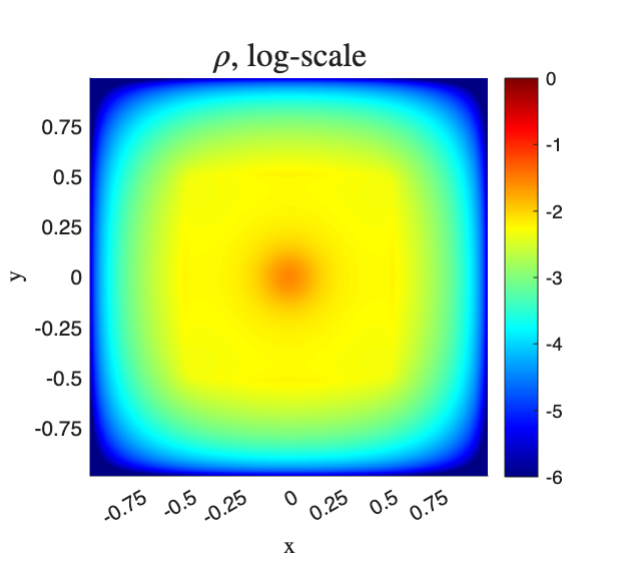}}%
      \msrbshowpanel[1.1pt]{b}%
    \end{minipage}\hfill%
    \begin{minipage}[b]{0.33\linewidth}\centering
      \sbox{\msrbplot}{%
        \includegraphics[trim={1 4 25 34},clip,width=\linewidth]{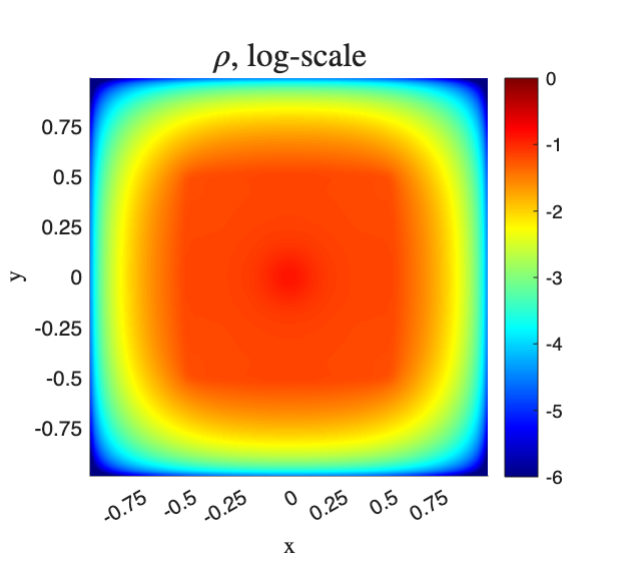}}%
      \msrbshowpanel[1.1pt]{c}%
    \end{minipage}
   \caption{(a) Pin-cell configuration (Sec.~\ref{sec:pin-cell}) with a purely
scattering exterior ($\sigma_s=100$) and a parametric interior. (b)--(c) Log-scale reference solutions for
$(\mu_a,\mu_s)=(0.2485,0.05919)$ and $(0.06589,0.1140)$, respectively}
\label{fig:pincell_variable}
\end{figure}

We consider a parametric pin-cell problem on $\Omega=[-1,1]^2$ with zero inflow boundary conditions and a Gaussian source $G(x,y)=\exp\!\left(-100(x^2+y^2)\right).$
As shown in Fig.~\ref{fig:pincell_variable}(a), the domain has a central parametric region $\Omega_{c}
=\{(x,y)\in\Omega: |x|\leq 0.5,\ |y|\leq 0.5\}$,
surrounded by a highly scattering medium. The cross sections are defined by
\begin{equation}
(\sigma_a, \sigma_s) =
\left\{
\begin{array}{ll}
    (\mu_a, \mu_s)\in[0.05,0.5]^2, &\quad (x,y)\in\Omega_c, \\
    (0, 100), &\quad \text { otherwise. }\end{array}
\right.
\end{equation}
The strong contrast between the central parametric region and the purely scattering exterior creates a challenging multiscale problem.  Fig.~\ref{fig:pincell_variable}(b) and (c) show two representative solutions on a logarithmic scale.

We use an $80\times80$ uniform spatial mesh and Chebyshev--Legendre angular quadrature with 30 azimuthal angles and 6 Gauss--Legendre points.
For ROM construction, we select 49 training samples on a
uniform tensor-product grid:
\begin{equation}
\displaystyle
    \mathscr{P}_{\mathrm{train}}
    = \{(\mu_a,\mu_s)=(0.05+i\Delta\mu,\,0.05+j\Delta\mu)
    : i,j=0,\ldots,6\},
    \quad \Delta\mu=0.075.  \label{eq:pincell_training_set}
\end{equation}
We then randomly draw 10 test samples from $[0.05,0.5]^2$ using \texttt{rng(10086)}, excluding training samples.

\textbf{Offline efficiency:}
Following Algorithm~\ref{alg:adaptive_svd_tolerance}, we set $\alpha_{\mathrm{svd}}=0.1$ and $N_w=2$, with a common residual reduction target $\tau_{\mathrm{rel},1}=\tau_{\mathrm{rel},2}=10^{-2}$. We evaluate the defect in  \eqref{eq:adaptive_acceptance} by either computing $\|\bvarepsilon_m\|_2$ directly or using the sweep-free bound  \eqref{eq:rte_defect_bound}, yielding AD-MSRB-FGMRES (direct) and AD-MSRB-FGMRES (sweep-free), respectively. At each training level, the direct strategy evaluates defects at 10 randomly selected active training parameters, whereas the sweep-free strategy evaluates the bound for all active training parameters.

To assess the offline cost, we separately time transport-sweep snapshot generation, adaptive tolerance selection, reduced-basis construction, and Arnoldi advancement. Since the reduced operators constructed during tolerance selection in the direct approach can be reused, we consistently account for operator construction as part of tolerance selection across all approaches. All costs are normalized by the average GMRES-DSA solve time. Arnoldi and transport-sweep times are averaged over the 49 training parameters, while the remaining times are reported as per-level totals.

As shown in Table~\ref{tab:pin-cell-dim}, although direct evaluation retains approximately $48\%$ fewer basis vectors (23 versus 44 in total), the sweep-free strategy reduces tolerance selection time by approximately $98\%$ at both levels. Moreover, extending direct evaluation from 10 to all 49 training parameters yields identical SVD tolerances and basis sizes (see Appendix~\ref{appendix:evaluation_sample}), suggesting that 10 samples suffice in this example. The other reported timings are modest, each below $8\%$ of the average GMRES-DSA solve time.

\begin{table}[htbp]
\centering
\caption{Basis selection and relative offline cost of AD-MSRB-FGMRES for the pin-cell problem, with $N_w=2$ and $\tau_{\mathrm{rel},1}=\tau_{\mathrm{rel},2}=10^{-2}$.
At each level, the direct strategy uses 10 randomly selected active training parameters and the sweep-free strategy uses all active ones. All costs are normalized by the average GMRES-DSA solve time ($\bar T_{\mathrm{GMRES\text{-}DSA}}=136.22\,\mathrm{s}$).}
\label{tab:pin-cell-dim}
\small

\setlength{\tabcolsep}{3pt}
\begin{msrbtable}%
\begin{tabular}{lccccccc}
\toprule
Strategy & Level $i$ & $\varepsilon_{\mathrm{svd},i}$ & $r_{\mathrm{svd},i}$ & $T_{\mathrm{selection}}$ & $T_{\mathrm{basis}}$ & $\overline{T}_{\mathrm{Arnoldi}}$ & $\overline{T}_{\mathrm{sweep}}$ \\
\midrule
\multirow{2}{*}{Direct} & 1 & $10^{-3}$ & 5 & 167.03\% & 6.82\% & 4.39\% & 5.07\% \\
 & 2 & $10^{-4}$ & 18 & 204.71\% & 5.72\% & 4.00\% & 5.10\% \\
\midrule
\multirow{2}{*}{Sweep-free} & 1 & $10^{-6}$ & 13 & 3.26\% & 4.96\% & 5.33\% & 5.16\% \\
 & 2 & $10^{-5}$ & 31 & 4.29\% & 7.52\% & 5.41\% & 5.34\% \\
\bottomrule
\end{tabular}%
\end{msrbtable}
\end{table}

\begin{figure}[htbp]
    \centering
    \begin{minipage}[b]{0.48\linewidth}\centering
      \sbox{\msrbplot}{%
        \includegraphics[trim={0 0 0 8},clip,width=\linewidth]{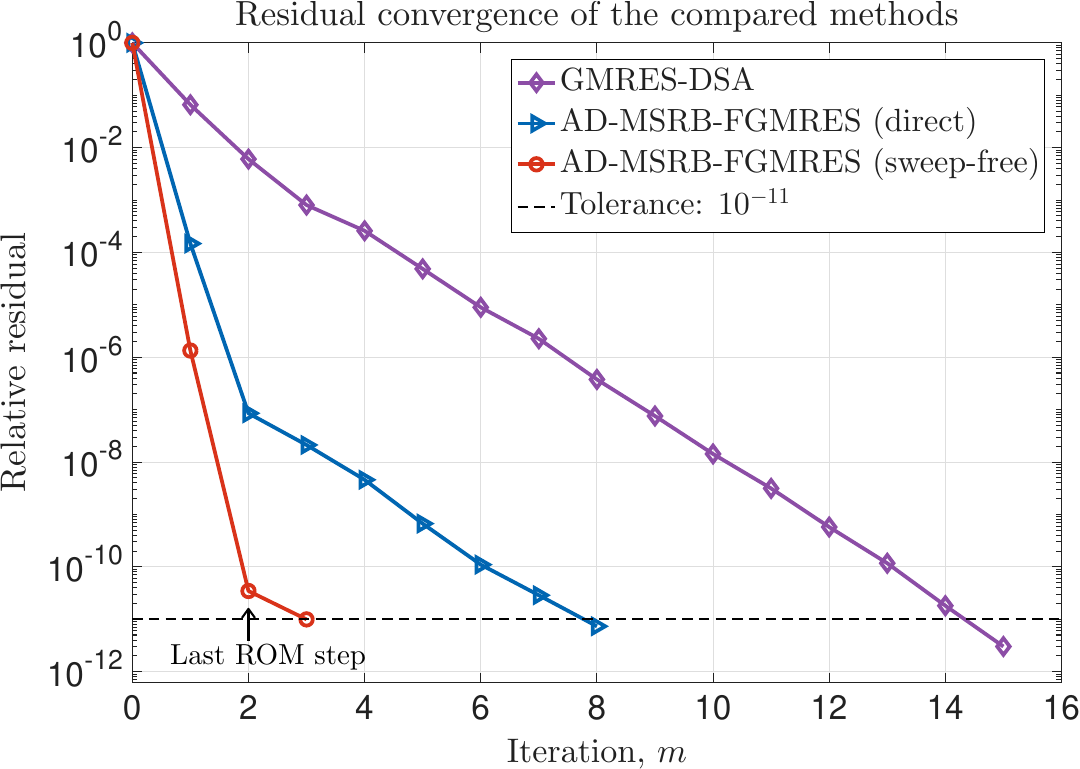}}%
      \msrbshowpanel[5pt]{a}%
    \end{minipage}\hfill%
    \begin{minipage}[b]{0.48\linewidth}\centering
      \sbox{\msrbplot}{%
        \includegraphics[trim={0 0 0 8},clip,width=\linewidth]{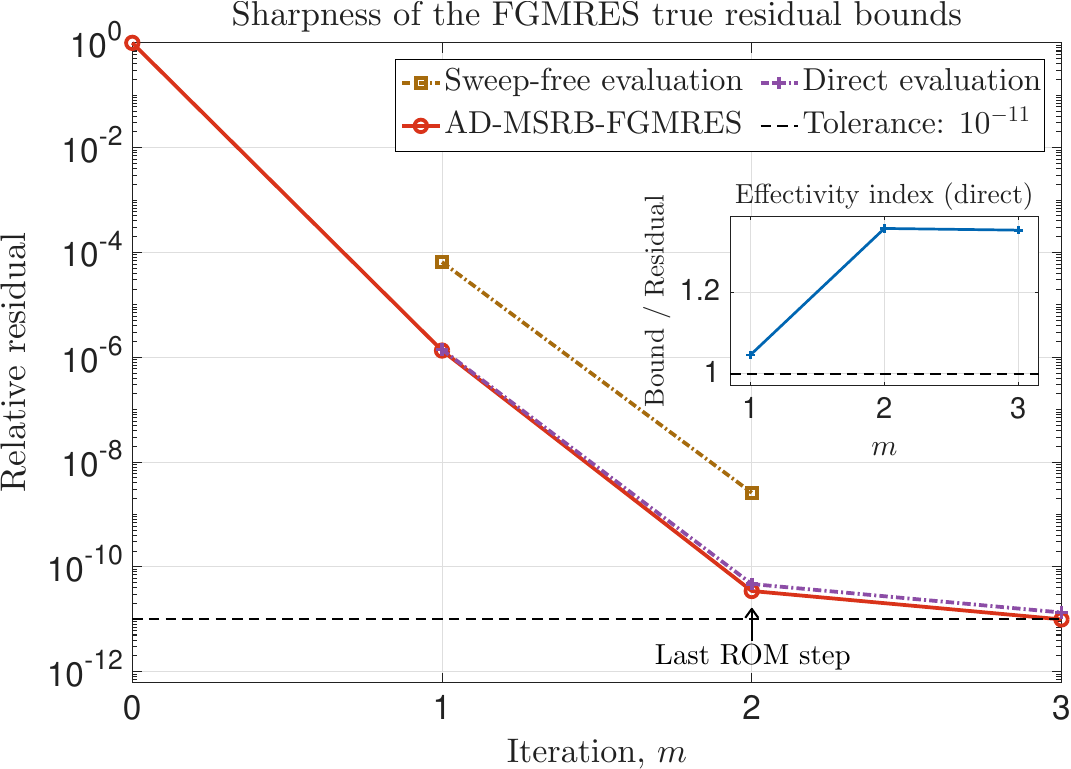}}%
      \msrbshowpanel[5pt]{b}%
    \end{minipage}
    \caption{Relative residual histories for the pin-cell problem in Sec.~\ref{sec:pin-cell}
    at $(\mu_a,\mu_s)=(0.2485,0.05919)$, with
$\tau_{\mathrm{rel},1}=\tau_{\mathrm{rel},2}=10^{-2}$ and $N_w=2$.
    (a) Comparison of the iterative solvers. (b) AD-MSRB-FGMRES (sweep-free) residuals and the corresponding
    direct evaluation bound and sweep-free bound. The inset shows the ratio
    of the direct evaluation bound to the residual norm}
    \label{fig:pincell}
\end{figure}

\textbf{Sharpness of the residual bound  and online performance:}    Fig.~\ref{fig:pincell}(a) shows that, for the test parameter $(\mu_a,\mu_s)=(0.2485,0.05919)$, AD-MSRB-FGMRES (sweep-free) reaches the $10^{-11}$ tolerance in $3$ iterations, compared with $8$ for the direct variant. Besides guiding offline basis construction, the bounds also provide one-step-ahead residual estimates during online solves. Fig.~\ref{fig:pincell}(b) compares the true and predicted residuals for AD-MSRB-FGMRES (sweep-free). The bound obtained by direct defect evaluation closely tracks the residual during both the ROM and DSA phases, with a bound-to-residual ratio of only $1.05$--$1.35$. The sweep-free bound is less tight but captures the residual decrease during the two ROM steps.

Table~\ref{tab:pincell_online} summarizes the online performance over 10 test parameters. The direct and sweep-free variants of AD-MSRB-FGMRES achieve speedups of $1.75\times$ and $4.11\times$ over GMRES-DSA, respectively. Although the sweep-free strategy retains larger reduced bases, it reduces the cost of offline tolerance selection and improves online convergence, lowering the average sweep count from $8.9$ to $3.9$. Together, these gains reduce the break-even number by approximately $45\%$, from $182$ to $100$ solves.

\begin{table}[htbp]
  \centering
  \small
  \caption{Online results for the pin-cell problem, with speedup relative to GMRES-DSA. Both variants use $N_w=2$ and $\tau_{\mathrm{rel},1}=\tau_{\mathrm{rel},2}=10^{-2}$, yielding basis sizes $(5,18)$ and $(13,31)$ for the direct and sweep-free strategies, respectively.}
  \label{tab:pincell_online}
\setlength{\tabcolsep}{3pt}
\begin{msrbtable}%
\begin{tabular}{lcccc}
  \toprule
  Method & $\bar n_{\mathrm{sweep}}$ & $\overline{\mathcal R}_{\infty}$
  & Speedup & $N_{\mathrm{BE}}$ \\
  \midrule
  GMRES-DSA                  & 15.5 & $5.14\times10^{-13}$ & $1.00\times$ & -- \\
  AD-MSRB-FGMRES (direct)    &  8.9 & $7.43\times10^{-13}$ & $1.75\times$ & 182 \\
  \textbf{AD-MSRB-FGMRES (sweep-free)}
  & 3.9 & $5.59\times10^{-13}$ & $\mathbf{4.11}\times$ & 100 \\
  \bottomrule
\end{tabular}%
\end{msrbtable}
\end{table}

\textbf{Influence of hyperparameters:}
We focus on the training-set size $N_{\mathrm{train}}$ and the iteration-dependent residual reduction targets $(\tau_{\mathrm{rel},1},\tau_{\mathrm{rel},2})$.
The effect of the number of ROM-preconditioned iterations $N_w$ was studied in \cite{tang2025synthetic}, while $\alpha_{\mathrm{svd}}$ mainly controls the tolerance search resolution. Table~\ref{tab:pincell_sensitivity}
compares three target combinations for $N_{\mathrm{train}}=25$ and $49$ using AD-MSRB-FGMRES (sweep-free) with $N_w=2$. All online metrics are averaged over the same 10 test parameters.

\begin{table}[htbp]
  \centering
  \small
  \caption{Sensitivity of AD-MSRB-FGMRES (sweep-free) for the pin-cell problem
  with $N_w=2$. Online metrics are averaged over the same 10 test parameters,
  and speedups are relative to GMRES-DSA ($136.22$ s).}
  \label{tab:pincell_sensitivity}
  \setlength{\tabcolsep}{3pt}
\begin{msrbtable}%
\begin{tabular}{ccccccc}
    \toprule
    \multicolumn{2}{c}{Hyper-parameters} & \multicolumn{5}{c}{Performance metrics} \\
    \cmidrule(lr){1-2}\cmidrule(lr){3-7}
    $N_{\mathrm{train}}$ & $\tau_{\mathrm{rel}}$
    & $r_{\mathrm{svd}}$ & $\bar n_{\mathrm{sweep}}$
    & $\overline{\mathcal R}_{\infty}$ & Speedup & $N_{\mathrm{BE}}$ \\
    \midrule
    25 & $(10^{-1},10^{-3})$ & $(10,25)$ & 6.5 & $5.95\times10^{-13}$ & $2.27\times$ & 84 \\
    25 & $(10^{-3},10^{-1})$ & $(15,22)$ & 5.3 & $7.91\times10^{-13}$ & $2.76\times$ & 73 \\
    25 & $(10^{-3},10^{-2})$ & $(15,22)$ & 5.3 & $7.91\times10^{-13}$ & $2.76\times$ & 73 \\
    \midrule
    49 & $(10^{-1},10^{-3})$ & $(10,38)$ & 3.6 & $2.59\times10^{-13}$ & $4.13\times$ & 100 \\
    49 & $(10^{-3},10^{-1})$ & $(16,33)$ & 3.3 & $1.90\times10^{-13}$ & $4.50\times$ & 97 \\
    49 & $(10^{-3},10^{-2})$ & $(16,40)$ & 3.1 & $9.20\times10^{-14}$ & $4.82\times$ & 96 \\
    \bottomrule
  \end{tabular}%
\end{msrbtable}
\end{table}

\begin{enumerate}
    \item\textit{Training-set size.} A larger training set improves online convergence but requires more basis vectors and greater offline effort. For $(\tau_{\mathrm{rel},1},\tau_{\mathrm{rel},2})=(10^{-3},10^{-2})$, increasing $N_{\mathrm{train}}$ from $25$ to $49$ reduces the average sweep count from $5.3$ to $3.1$ and increases the speedup from $2.76\times$ to $4.82\times$. Although the break-even number rises from $73$ to $96$ solves, the larger training set becomes more beneficial for
    sufficiently many online solves.

    \item \textit{Iteration-dependent residual reduction targets.} For both training sets, imposing a tighter target in the first iteration and a looser one in the second leads to faster convergence than the reverse ordering. For $N_{\mathrm{train}}=49$, relaxing the second target from $10^{-2}$ to $10^{-1}$ reduces the corresponding basis size from $40$ to $33$, with only a slight increase in the average sweep count from $3.1$ to $3.3$. We therefore recommend a tighter initial target to reduce the dominant low-frequency error, followed by a looser target to limit basis growth.
\end{enumerate}

\subsubsection{Lattice problem\label{sec:lattice}}
\begin{figure}[htbp]
    \centering
    \begin{minipage}[b]{0.27\linewidth}\centering
      \sbox{\msrbplot}{%
        \includegraphics[trim={0 -8 0 11},clip,width=\linewidth]{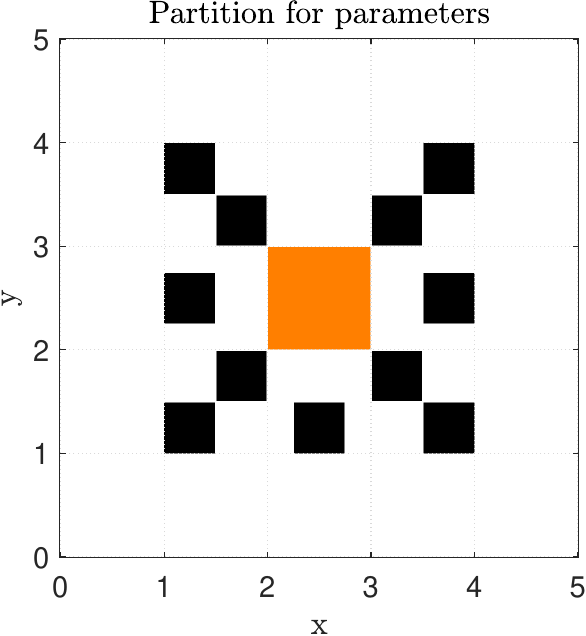}}%
      \msrbshowpanel[1.8pt]{a}%
    \end{minipage}\hfill%
    \begin{minipage}[b]{0.33\linewidth}\centering
      \sbox{\msrbplot}{%
        \includegraphics[trim={1 4 25 28},clip,width=\linewidth]{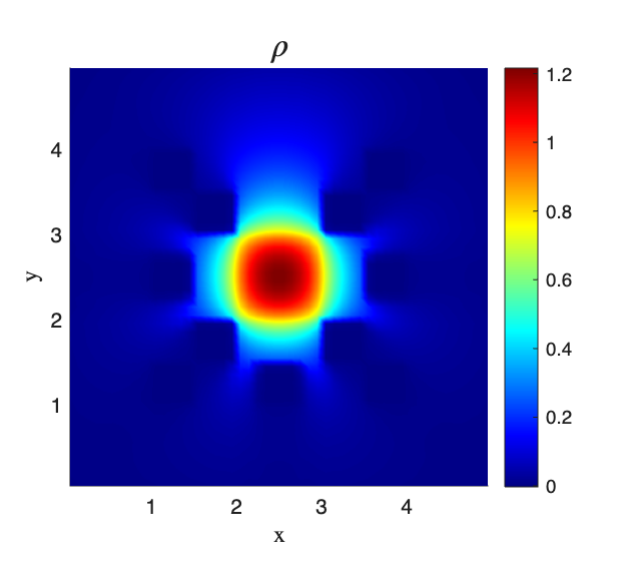}}%
      \msrbshowpanel[1.5pt]{b}%
    \end{minipage}\hfill%
    \begin{minipage}[b]{0.33\linewidth}\centering
      \sbox{\msrbplot}{%
        \includegraphics[trim={1 4 25 28},clip,width=\linewidth]{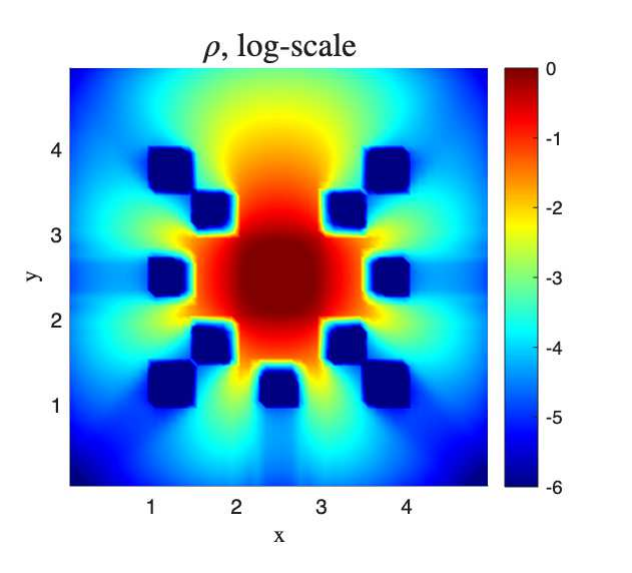}}%
      \msrbshowpanel[1.5pt]{c}%
    \end{minipage}
    \caption{
    (a) Material configuration for the lattice problem in Sec.~\ref{sec:lattice}.
    (b) Reference solution $\brho$ and (c) the same solution on a logarithmic scale for $(\mu_a,\mu_s)=(97.2353,1.0507)$}
    \label{fig:lattice_variable}
\end{figure}

We consider a parametric lattice problem on $\Omega=[0,5]^2$ with zero inflow boundary conditions. Fig.~\ref{fig:lattice_variable}(a) shows the material configuration. The black regions are purely absorbing, with $(\sigma_a,\sigma_s)=(\mu_a,0)$, whereas the surrounding regions are purely scattering, with $(\sigma_a,\sigma_s)=(0,\mu_s)$. Here, $\mu_a\in[95,105]$ and $\mu_s\in[0.5,1.5]$. A unit source is prescribed in the central orange region as
\begin{equation}
G(x,y)=
\begin{cases}
1, & |x-2.5|<0.5,\quad |y-2.5|<0.5,\\
0, & \text{otherwise}.
\end{cases}
\end{equation}

We use a $50\times50$ uniform spatial mesh and Chebyshev--Legendre angular quadrature with 40 azimuthal angles and 6 Gauss--Legendre points. For ROM construction, we select 121 training samples on an $11\times11$ uniform tensor-product grid over the parameter domain:
\begin{equation}
    \mathscr{P}_{\mathrm{train}}
    = \bigl\{(\mu_a,\mu_s)=(95+i,\,0.5+0.1j)
    :\ i,j=0,\ldots,10\bigr\}.
\end{equation}
We randomly draw 10 test pairs from the same domain, excluding $\mathscr{P}_{\mathrm{train}}$.

\textbf{Offline efficiency:} We use $N_w=3$ and progressively relaxed targets $\tau_{\mathrm{rel},i}=10^{-3}\times10^{i-1}$. As shown in Table~\ref{tab:lattice-dim}, the selected SVD tolerances relax from $10^{-5}$ to $10^{-2}$, while the basis dimensions increase from $9$ to $19$. SVD-based basis construction is the most expensive reported component, averaging $51.8\%$ of one GMRES-DSA solve per iteration,  consistent with its $\mathcal{O}(N_{\mathrm{DOF}}N_{\upsilon}N_{\mathrm{train}}^2)$ scaling. Sweep-free tolerance selection averages $14.3\%$, while all other reported timings are below $9\%$.

\begin{table}[htbp]
  \centering
  \small
  \caption{Basis selection and relative offline cost for the lattice problem with $N_w=3$ and residual reduction targets
$\tau_{\mathrm{rel},i}=10^{-3}\times 10^{i-1}$.
  Costs are normalized by the average GMRES-DSA solve time
($T_{\mathrm{GMRES\text{-}DSA}}=36.72\,\mathrm{s}$).}
  \label{tab:lattice-dim}
  \setlength{\tabcolsep}{3pt}
\begin{msrbtable}%
\begin{tabular}{ccccccc}
    \toprule
   Level $i$ & $\varepsilon_{\mathrm{svd},i}$ & $r_{\mathrm{svd},i}$ & $T_{\mathrm{selection}}$ & $T_{\mathrm{basis}}$ & $\overline{T}_{\mathrm{Arnoldi}}$ & $\overline{T}_{\mathrm{sweep}}$ \\
\midrule
1 & $10^{-5}$ & 9 & 14.16\% & 53.43\% & 8.10\% & 7.65\% \\
2 & $10^{-3}$ & 16 & 14.42\% & 48.48\% & 8.34\% & 8.30\% \\
3 & $10^{-2}$ & 19 & 14.46\% & 53.58\% & 8.39\% & 7.69\% \\
    \bottomrule
  \end{tabular}%
\end{msrbtable}
\end{table}

\begin{figure}[htbp]
    \centering
    \begin{minipage}[b]{0.48\linewidth}\centering
      \sbox{\msrbplot}{%
        \includegraphics[trim={0 0 0 8},clip,width=\linewidth]{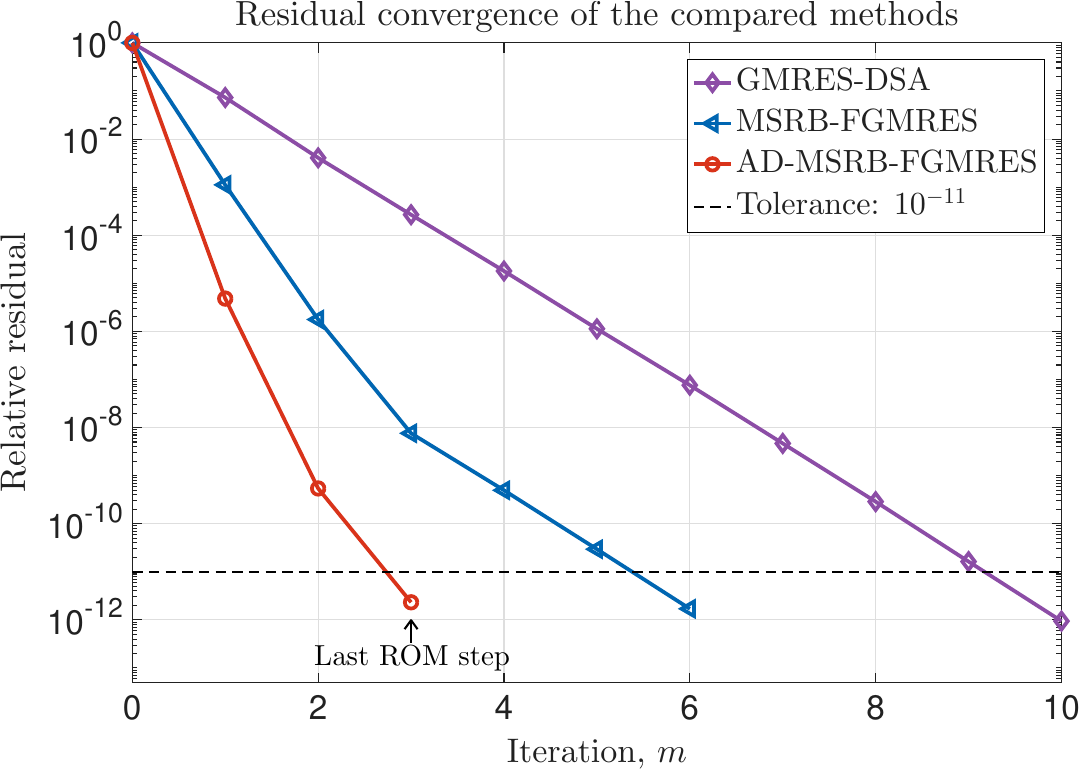}}%
      \msrbshowpanel[5pt]{a}%
    \end{minipage}\hfill%
    \begin{minipage}[b]{0.48\linewidth}\centering
      \sbox{\msrbplot}{%
        \includegraphics[trim={0 0 0 8},clip,width=\linewidth]{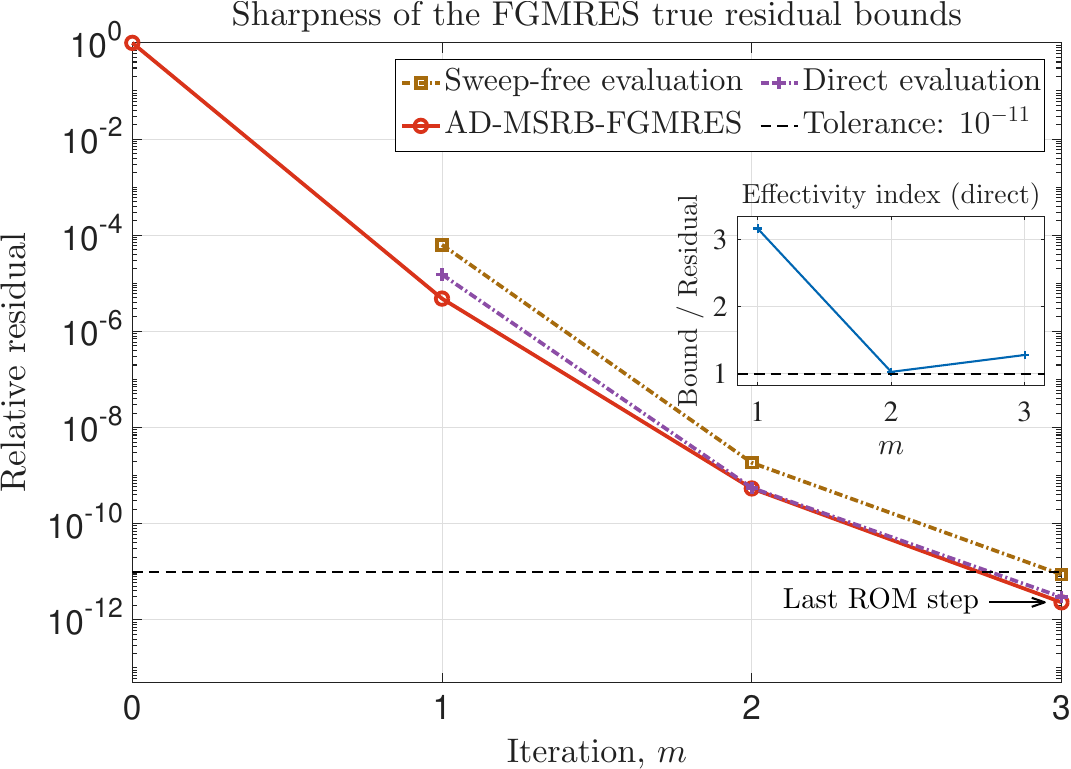}}%
      \msrbshowpanel[5pt]{b}%
    \end{minipage}
    \caption{Relative residual histories for the lattice problem in Sec.~\ref{sec:lattice}
    at $(\mu_a,\mu_s)=(97.2353,1.0507)$, with
    $\tau_{\mathrm{rel},i}=10^{-3}\times10^{i-1}$ and $N_w=3$.
    (a) Comparison of iterative solvers. AD-MSRB-FGMRES uses the sweep-free bound,
    while MSRB-FGMRES uses a fixed SVD tolerance of $10^{-2}$ (loose).
    (b) AD-MSRB-FGMRES (sweep-free) residuals and the corresponding
    direct evaluation bound and sweep-free bound. The inset shows the ratio
    of the direct evaluation bound to the residual norm}
    \label{fig:lattice}
\end{figure}

\textbf{Bound sharpness:}  As shown in Fig.~\ref{fig:lattice}, AD-MSRB-FGMRES reaches the $10^{-11}$ tolerance in $3$ iterations, compared with $6$ for MSRB-FGMRES with a loose fixed SVD tolerance of $10^{-2}$. Both bounds closely follow the residual, with direct evaluation providing a tighter estimate. The sweep-free bound is tighter here than in the pin-cell problem, partly because the moderate scattering cross sections limit the ellipsoid radius in Theorem~\ref{thm:rte_defect_bound}, while the large material coefficients occur in purely absorbing regions and thus do not directly contribute to this radius.

\begin{table}[htbp]
  \centering
  \small
  \caption{Online performance for the lattice problem with $N_w=3$ over 10 test parameters. MSRB-FGMRES uses fixed SVD tolerances of $10^{-2}$ (loose) and $10^{-5}$ (tight), while AD-MSRB-FGMRES (sweep-free) uses $\tau_{\mathrm{rel},i}=10^{-3}\times10^{i-1}$.}
  \label{tab:lattice_online}
  \setlength{\tabcolsep}{3pt}
\begin{msrbtable}%
\begin{tabular}{lccccc}
    \toprule
    Method & $r_{\mathrm{svd}}$ & $\overline{\mathcal{R}}_{\infty}$ &
    $\bar n_{\mathrm{sweep}}$ & Speedup & $N_{\mathrm{BE}}$ \\
    \midrule
    GMRES-DSA & -- & $8.53\times10^{-13}$ & 10.7 & $1.00\times$ & -- \\
MSRB-FGMRES (loose) & $(3,7,14)$ & $6.25\times10^{-13}$ & 7.0 & $1.62\times$ & 589 \\
\textbf{AD-MSRB-FGMRES} & $(9,16,19)$ & $1.08\times10^{-12}$ & 4.3 & $2.75\times$ & 359 \\
MSRB-FGMRES (tight) & $(9,29,26^{\mathrm{a}})$ & $1.92\times10^{-12}$ & 3.3 & $3.43\times$ & 301 \\
    \bottomrule
  \end{tabular}%
\end{msrbtable}
  \par\smallskip
  \begin{minipage}{\linewidth}\footnotesize
    \textsuperscript{a}\,Excluding converged training samples leaves 27 active
    samples at the third level of MSRB-FGMRES (tight).
  \end{minipage}
\end{table}

\textbf{Basis storage and online convergence trade-off:} Table~\ref{tab:lattice_online} illustrates how the sweep-free bound guides basis selection to balance storage and online efficiency. Compared with the loose fixed-tolerance variant, AD-MSRB-FGMRES increases the total basis size from $24$ to $44$, but reduces online runtime by $41.1\%$ and the break-even count from 589 to 359. Compared with the tight variant, it retains $31.3\%$ fewer basis vectors ($44$ versus $64$) at the cost of one additional sweep on average. By progressively relaxing the residual reduction targets, AD-MSRB-FGMRES maintains the same initial basis size as the tight variant while limiting basis growth at subsequent levels, thereby balancing storage and online convergence.

\subsection{Adaptive MSRB-FCG for Three-Dimensional Diffusion Problems \label{sec:num_fcg}}
To assess the sharpness of the proposed energy-error bounds and the numerical performance of MSRB-FCG, we consider the following steady-state diffusion problem on $\Omega\subset \mathbb{R}^3$:
\begin{equation}
\begin{cases}
-\nabla \cdot \bigl(\mathcal{K}(\boldsymbol{\mu}) \nabla u(\boldsymbol{\mu})\bigr)
= f(\boldsymbol{\mu}),
& \text{in } \Omega, \\
u(\boldsymbol{\mu}) = g_{D}(\bmu),
& \text{on } \Gamma_D, \\
\bigl(\mathcal{K}(\bmu)\nabla u(\bmu)\bigr)
\cdot \mathbf{n} = g_{N}(\bmu),
& \text{on } \Gamma_N,
\end{cases}
\end{equation}
where $\mathcal{K}(\bmu)$ is the parameter-dependent diffusion
coefficient or tensor, $f(\bmu)$ is the source term, $\mathbf{n}$ denotes the outward unit normal to $\partial\Omega$,
and $\Gamma_D$ and $\Gamma_N$ are disjoint parts of $\partial\Omega$ satisfying $\Gamma_D\cup\Gamma_N=\partial\Omega$.
The spatial domain is discretized using a uniform $80\times80\times80$ mesh of $Q_1$ elements with $2\times2\times2$ Gauss--Legendre quadrature.

\textbf{Comparison protocol:} We compare adaptive MSRB-FCG (AD-MSRB-FCG) with fixed-tolerance MSRB-FCG, standard CG, and geometric multigrid-preconditioned FCG (GMG-FCG). Both MSRB-FCG variants use ROM preconditioners for the first $N_w$ iterations and then switch to GMG. AD-MSRB-FCG selects SVD tolerances using the incremental Cholesky approach described in Sec.~\ref{sec:adaptive_selection_FCG}.

All methods start from a zero initial guess and stop when the relative Euclidean residual falls below $10^{-10}$ or the iteration count reaches 1000.
For GMG, the mesh hierarchy and interpolation operators are reused across parameters, while the costs of rebuilding parameter-dependent coarse operators and solver data are included in the setup cost.

Over the test set $\mathscr P_{\mathrm{test}}$, we report the average iteration count and final relative $\ell^2$ residual:
\begin{equation}
    \bar n_{\mathrm{iter}}
    =
    \frac{1}{|\mathscr P_{\mathrm{test}}|}
    \sum_{\bmu\in\mathscr P_{\mathrm{test}}}
    n_{\mathrm{iter}}(\bmu),
    \qquad
    \bar{\mathcal R}_2
    =
    \frac{1}{|\mathscr P_{\mathrm{test}}|}
    \sum_{\bmu\in\mathscr P_{\mathrm{test}}}
    \frac{\|\mathbf f(\bmu)-\BA_\bmu\tilde{\bu}(\bmu)\|_2}
    {\|\mathbf f(\bmu)\|_2},
\end{equation}
where $n_{\mathrm{iter}}(\bmu)$ and $\tilde{\bu}(\bmu)$ denote the iteration count and final numerical solution, respectively. Speedup and $N_{\mathrm{BE}}$ are computed as in the RTE examples, with CG replacing GMRES-DSA as the baseline method.

\subsubsection{Isotropic diffusion\label{sec:isotropic}}
We consider an isotropic diffusion problem on $\Omega = [0,1]^3$ with Dirichlet boundary conditions, following \cite{hou2023reduced}:
\begin{subequations}
\begin{align}
\mathcal{K}(\bmu)
&=1+10^{\mu_1}\sin^2(20\pi\phi), \\
g_D(\bmu)
&=(3-\mu_2)\cos(10\pi\phi)
+(\mu_2-2)\cos\left(10\pi(x+y+z)\right),
\end{align}
\end{subequations}
where
\begin{equation}\phi = (x-\frac{1}{2})^2
+4(y-\frac{1}{2})^2
+(z-\frac{1}{2})^2.
\end{equation}
The source term is
\begin{equation}
f=300\pi^2\sin(\pi x)\sin(\pi y)\sin(\pi z).\end{equation}
The large variations and rapid oscillations in the diffusion coefficient make this problem challenging for standard CG.

The ROMs are constructed using 121 training parameter pairs $(\mu_1,\mu_2)$ on an $11\times11$ uniform grid over $\mathscr{P}=[2,3]^2$, with spacings $\Delta\mu_1=\Delta\mu_2=0.1$. For the online tests, we randomly draw 30 test pairs from $\mathscr{P}\setminus\mathscr{P}_{\mathrm{train}}$ using MATLAB's rng(10086).

\textbf{Offline efficiency:} We set $N_w=2$,
$N_{\mathrm{eva}}=10$, and $t=2$, with iteration-dependent reduction targets $\tau_{\mathrm{rel},i}=10^{-4}\times 10^{i-1}$.
The offline stage begins with CG solves for all 121 training parameters. At each training level, we adaptively select the SVD tolerance as described in Sec.~\ref{sec:adaptive_selection_FCG}, construct the reduced basis and operators using the snapshots in \eqref{eq:fcg_snapshot}, and perform one FCG iteration to update $\bu_m$. Table~\ref{tab:poi_offline_adaptive} summarizes the resulting basis sizes and selected offline costs, with $T_{\mathrm{FCG}}$ averaged over the training parameters and other timings reported as measured.

\begin{table}[htbp]
\centering
\small
\caption{Basis selection and relative offline costs for the isotropic diffusion problem with $N_w=2$, $t=2$, and $N_{\mathrm{eva}}=10$. The residual reduction targets are $\tau_{\mathrm{rel},i}=10^{-4}\times10^{i-1}$. Costs are normalized by the average CG solve time ($\bar T_{\mathrm{CG}}=1.62\,\mathrm{s}$).}
\label{tab:poi_offline_adaptive}
\setlength{\tabcolsep}{3pt}
\begin{msrbtable}%
\begin{tabular}{ccccccc}
\toprule
Iteration $i$ & $\epsilon_{\mathrm{svd},i}$ & $r_{\mathrm{svd},i}$ & $T_{\mathrm{eva}}$ & $T_{\mathrm{basis}}$ & $T_{\mathrm{operator}}$ & $\bar T_{\mathrm{FCG}}$ \\
\midrule
1 & $10^{-5}$ & 7 & 4.13\% & 224.26\% & 9.26\% & 4.99\% \\
2 & $10^{-3}$ & 10 & 5.44\% & 217.12\% & 6.52\% & 4.90\% \\
\bottomrule
\end{tabular}%
\end{msrbtable}
\end{table}

A standard CG solve takes only $1.62\,\mathrm{s}$ on average, with its cost dominated by sparse matrix-vector products. Basis construction, however, involves snapshot matrices with approximately $5\times10^5$ degrees of freedom and incurs a computational cost equivalent to 2.17–2.24 CG solves per level. Despite the large matrix size, only 7 or 10 modes are retained, reflecting the low-dimensional structure of the correction snapshots in this  problem. In contrast, tolerance selection and reduced operator construction cost only $4.79\%$ and $7.89\%$ of a CG solve per iteration on average, respectively.

\begin{figure}[ht]
    \centering
    \begin{minipage}[c]{0.45\linewidth}
        \centering
        \begin{minipage}[b]{1.0\linewidth}\centering
          \sbox{\msrbplot}{%
            \includegraphics[trim={31 39 128 70},clip,width=\linewidth]{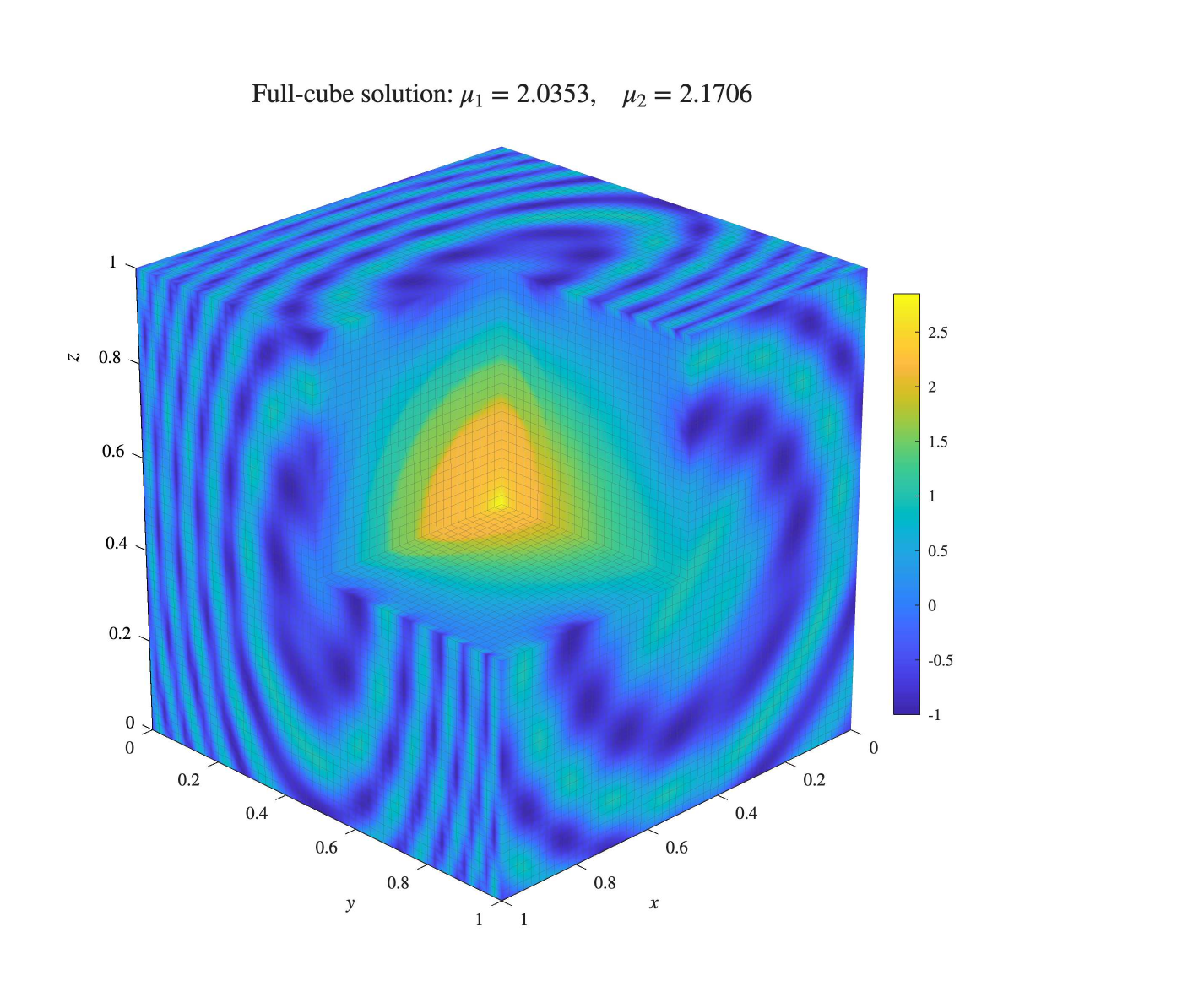}}%
          \msrbshowpanel{a}%
        \end{minipage}
    \end{minipage}\hfill%
    \begin{minipage}[c]{0.50\linewidth}
        \centering
        \begin{minipage}[b]{1.0\linewidth}\centering
          \sbox{\msrbplot}{%
            \includegraphics[trim={0 0 0 0},clip,width=\linewidth]{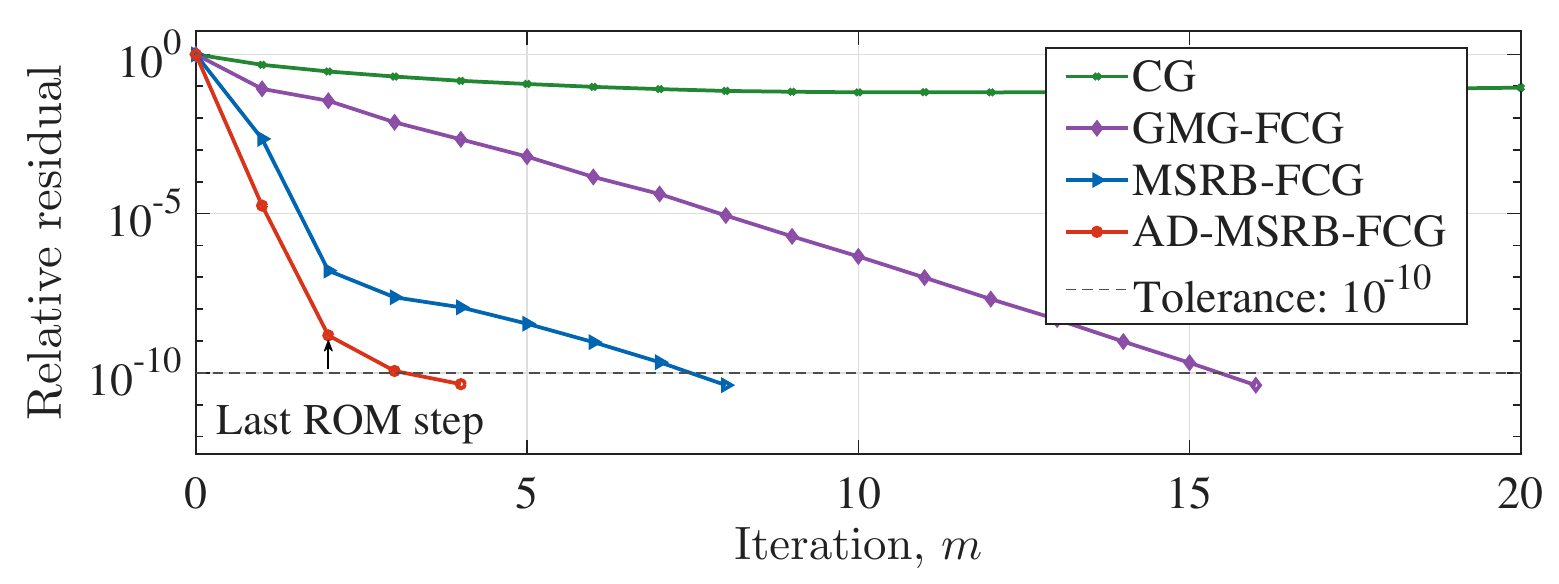}}%
          \msrbshowpanel{b}%
        \end{minipage}
        \par\smallskip
        \begin{minipage}[b]{1.0\linewidth}\centering
          \sbox{\msrbplot}{%
            \includegraphics[trim={0 0 0 0},clip,width=\linewidth]{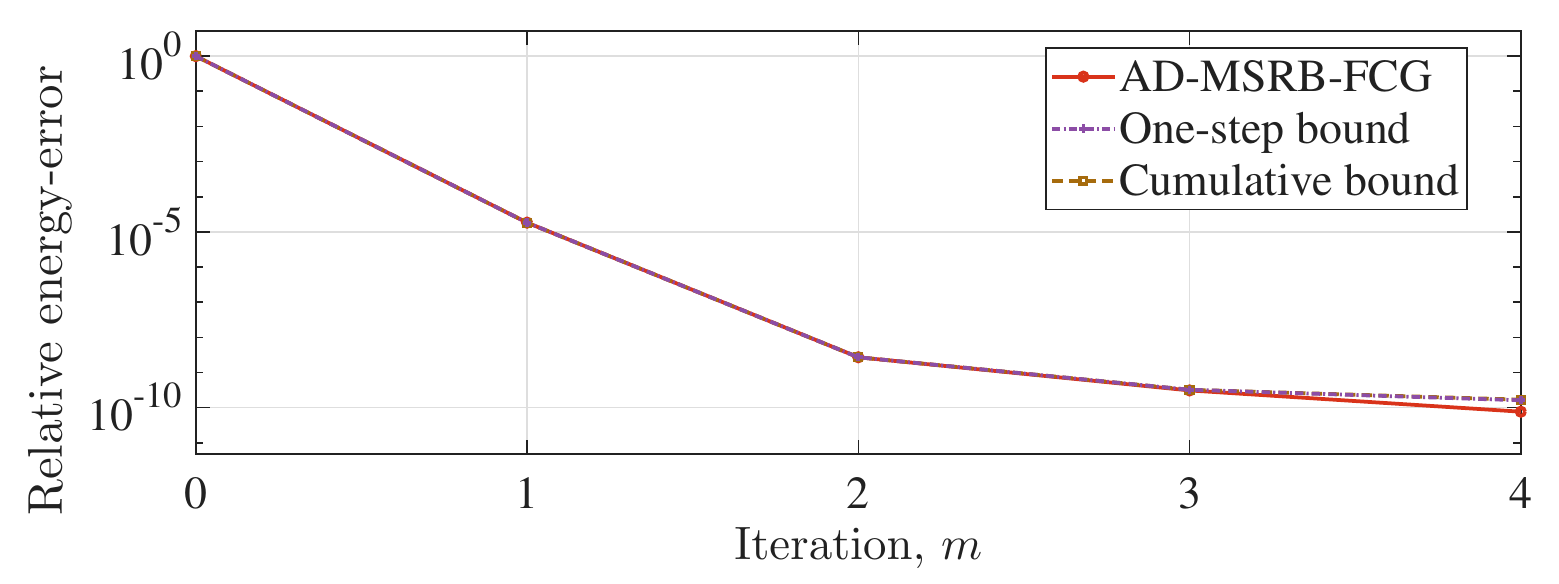}}%
          \msrbshowpanel{c}%
        \end{minipage}
    \end{minipage}
    \caption{Results for the isotropic diffusion problem in
    Sec.~\ref{sec:isotropic} with
    $\tau_{\mathrm{rel},i}=10^{-4}\times10^{i-1}$, $N_w=2$,
    and $(\mu_1,\mu_2)=(2.0353,2.1706)$.
    (a) Numerical solution obtained by AD-MSRB-FCG.
    (b) Relative residual histories of the four methods.
    (c) Relative energy error of AD-MSRB-FCG and the corresponding one-step and cumulative bounds.}
    \label{fig:isotropic}
\end{figure}

\textbf{Bound sharpness:} Fig.~\ref{fig:isotropic}(c) compares the relative energy error with the one-step bound and the cumulative bound, the latter obtained by multiplying the successive contraction factors in Theorem~\ref{thm: TAR_FCG_ROM}.
Both bounds are nearly indistinguishable from the true energy error. This close agreement implies that accurate ROM corrections leave little room for further error reduction through FCG orthogonalization in this example.

\textbf{Online performance:} Fig.~\ref{fig:isotropic} and Table~\ref{tab:poi_online} demonstrate the benefit of adaptive MSRB-FCG. With only five additional basis vectors, AD-MSRB-FCG reduces the average iteration count by more than half, from $6.3$ to $2.8$, and achieves speedups of $4.83\times$, $3.00\times$, and $1.70\times$ over CG, GMG-FCG, and MSRB-FCG, respectively. The break-even number of solves is also reduced from $274$ to $228$, by approximately $17\%$.

\begin{table}[htbp]
\centering
\small
\caption{Online results for the 3D isotropic diffusion problem in Sec.~\ref{sec:isotropic} with $N_w=2$ and $t=2$. MSRB-FCG uses a fixed SVD tolerance of $10^{-3}$ (basis sizes $(4,8)$), while AD-MSRB-FCG uses reduction targets $(10^{-4},10^{-3})$ (basis sizes $(7,10)$).}
\label{tab:poi_online}
\setlength{\tabcolsep}{3pt}
\begin{msrbtable}%
\begin{tabular}{lcccc}
\toprule
Method & $\bar n_{\mathrm{iter}}$ & $\overline{\mathcal R}_2$ & Speedup & $N_{\mathrm{BE}}$ \\
\midrule
CG & 268.7 & $9.47\times10^{-11}$ & $1.00\times$ & -- \\
GMG-FCG & 16.0 & $6.13\times10^{-11}$ & $1.61\times$ & -- \\
MSRB-FCG & 6.3 & $5.26\times10^{-11}$ & $2.85\times$ & 274 \\
\textbf{AD-MSRB-FCG} & 2.8 & $4.63\times10^{-11}$ & $\mathbf{4.83\times}$ & 228 \\
\bottomrule
\end{tabular}%
\end{msrbtable}
\end{table}

\textbf{Influence of hyperparameters:}
Table~\ref{tab:iso_parameter_test} examines the effects of the number of iterations with ROM preconditioning $N_w$, the reduction targets
$\boldsymbol{\tau}_{\mathrm{rel}}$, and the FCG orthogonalization truncation parameter $t$ while keeping other  offline parameters fixed. With a uniform reduction target $\boldsymbol{\tau}_{\mathrm{rel}}=10^{-2}$,  increasing $N_w$ from 2 to 3 more than halves the average iteration count, reducing the break-even number. For $N_w=2$, both non-uniform schedules improve online convergence, while tightening the initial target achieves comparable performance with fewer basis vectors than the reverse strategy.

Since the FCG truncation parameter $t=1$ already provides full orthogonalization during the two-level ROM phase, we examine the effect of larger $t$ with $N_w=3$ and loose reduction targets, where additional
orthogonalization may be beneficial. The results suggest that increasing $t$ can partly compensate for lower ROM accuracy.

\begin{table}[htbp]
\centering
\caption{Sensitivity of AD-MSRB-FCG to hyperparameters for the isotropic diffusion problem. Online performance is evaluated over 30 test parameters.}
\label{tab:iso_parameter_test}
\small
\setlength{\tabcolsep}{3pt}
\begin{msrbtable}%
\begin{tabular}{cccccccc}
\toprule
\multicolumn{3}{c}{Hyperparameters} & \multicolumn{5}{c}{Performance metrics} \\
\cmidrule(lr){1-3}\cmidrule(lr){4-8}
$N_w$ & $t$ & $\boldsymbol{\tau}_{\mathrm{rel}}$ & $r_{\mathrm{svd}}$ & $\bar n_{\mathrm{iter}}$ & $\overline{\mathcal R}_2$ & Speedup & $N_{\mathrm{BE}}$ \\
\midrule
2 & 1 & $(10^{-2},10^{-2})$ & $(3,5)$ & 9.5 & $5.81\times10^{-11}$ & $2.28\times$ & 316 \\
3 & 1 & $(10^{-2},10^{-2},10^{-2})$ & $(3,5,12)$ & 4.3 & $3.95\times10^{-11}$ & $3.35\times$ & 266 \\
\midrule
2 & 1 & $(10^{-3},10^{-1})$ & $(5,5)$ & 6.9 & $6.42\times10^{-11}$ & $2.66\times$ & 285 \\
2 & 1 & $(10^{-1},10^{-3})$ & $(3,8)$ & 6.5 & $5.65\times10^{-11}$ & $2.72\times$ & 281 \\
\midrule
3 & 1 & $(10^{-1},10^{-1},10^{-1})$ & $(3,3,9)$ & 6.6 & $5.67\times10^{-11}$ & $2.85\times$ & 286 \\
3 & 3 & $(10^{-1},10^{-1},10^{-1})$ & $(3,3,9)$ & 6.4 & $6.38\times10^{-11}$ & $2.89\times$ & 287 \\
\bottomrule
\end{tabular}%
\end{msrbtable}
\end{table}

\subsubsection{Anisotropic diffusion\label{sec:anisotropy}}
Following \cite{santo2018multi}, we consider an anisotropic
diffusion problem on $\Omega=(0,1)^3$, partitioned into four
subdomains
\begin{equation}
    \Omega_{1+2i+j}=(0,1)\times I_i\times I_j,
    \qquad i,j\in\{0,1\},
\end{equation}
where $I_0=(0,0.5)$ and $I_1=(0.5,1)$.
The diffusion tensor is given by
\begin{equation}
    \mathcal{K}(\br;\bmu)
    =v(\br)\operatorname{diag}(1,1,10^{-2}),
    \qquad
    v(\br)=
    \begin{cases}
        v_j, & \br\in\Omega_j,\quad j=1,2,3,\\
        1, & \br\in\Omega_4.
    \end{cases}
\end{equation}
We impose homogeneous Neumann conditions on
$\Gamma_N=\{\br\in\partial\Omega:x=1\}$ and homogeneous
Dirichlet conditions elsewhere.
The directional contrast of $10^2$ and coefficient jumps across
subdomain interfaces lead to a poorly conditioned linear system.
The source term is
\begin{equation}
    f(\br;\bmu)=\sigma+\frac{1}{\sigma}
    \exp\!\left(-\frac{\|\br-\br_0\|^2}{\sigma}\right).
    \label{eq:ani_source}
\end{equation}
The seven-dimensional parameter vector is
\begin{equation}
    \bmu=(v_1,v_2,v_3,\br_0,\sigma)
    \in\mathscr{P}=[0.1,1]^3\times[0.4,0.6]^3
    \times[0.25,0.5].
\end{equation}
We generate 600 training samples using a Sobol sequence \cite{sobol1967distribution} and randomly draw 30 test samples
from $\mathscr{P}\setminus\mathscr{P}_{\mathrm{train}}$ using a fixed seed.

\textbf{Offline efficiency: } We set $\tau_{\mathrm{rel},i}=10^{-4}\times10^{i-1}$, $N_w=3$, $N_{\mathrm{eva}}=10$, and $t=2$. We use 600 training parameters and adaptively select the SVD tolerance as described in Sec.~\ref{sec:adaptive_selection_FCG}. As shown in Table~\ref{tab:santo_offline_incremental}, basis construction is the most expensive reported step due to the SVD of large snapshot matrices, while one FCG iteration costs less than $4.4\%$ of an average CG solve. Incremental Cholesky updates reduce the combined cost of tolerance selection and reduced-operator construction by about $61\%$, yielding iteration-wise speedups of $2.42\times$--$2.71\times$ over the direct strategy.

\begin{table}[htbp]
\centering
\caption{Basis selection and relative offline costs for the anisotropic diffusion problem with $N_w=3$, $t=2$, $N_{\mathrm{eva}}=10$, and $\tau_{\mathrm{rel}, i}=10^{-4}\times10^{i-1}$. Costs are normalized by $\bar T_{\mathrm{CG}}=4.90\,\mathrm{s}$. Direct rebuilds the ROM at each tolerance trial, while Incremental updates the existing Cholesky factors. Selection speedup is the Direct-to-Incremental ratio of $T_{\mathrm{eva}}+T_{\mathrm{operator}}$.}
\label{tab:santo_offline_incremental}
\small

\setlength{\tabcolsep}{3pt}
\begin{msrbtable}%
\begin{tabular}{cccccccccc}
\toprule
& & & & & \multicolumn{2}{c}{Direct} & \multicolumn{2}{c}{Incremental} & \\
\cmidrule(lr){6-7}\cmidrule(lr){8-9}
Iteration $i$ & $\epsilon_{\mathrm{svd},i}$ & $r_{\mathrm{svd},i}$ & $T_{\mathrm{basis}}$ & $\bar T_{\mathrm{FCG}}$ & $T_{\mathrm{eva}}$ & $T_{\mathrm{operator}}$ & $T_{\mathrm{eva}}$ & $T_{\mathrm{operator}}$ & \shortstack{Selection\\speedup} \\
\midrule
1 & $10^{-5}$ & 98 & 494.30\% & 2.37\% & 34.22\% & 38.28\% & 2.71\% & 25.93\% & $2.53\times$ \\
2 & $10^{-4}$ & 355 & 412.66\% & 4.34\% & 112.76\% & 178.79\% & 6.03\% & 101.67\% & $2.71\times$ \\
3 & $10^{-3}$ & 398 & 352.25\% & 4.19\% & 108.73\% & 173.82\% & 6.84\% & 109.92\% & $2.42\times$ \\
\bottomrule
\end{tabular}%
\end{msrbtable}

\end{table}

\begin{figure}[ht]
    \centering
    \begin{minipage}[c]{0.45\linewidth}
        \centering
        \begin{minipage}[b]{1.0\linewidth}\centering
          \sbox{\msrbplot}{%
            \includegraphics[trim={26 10 82 54},clip,width=\linewidth]{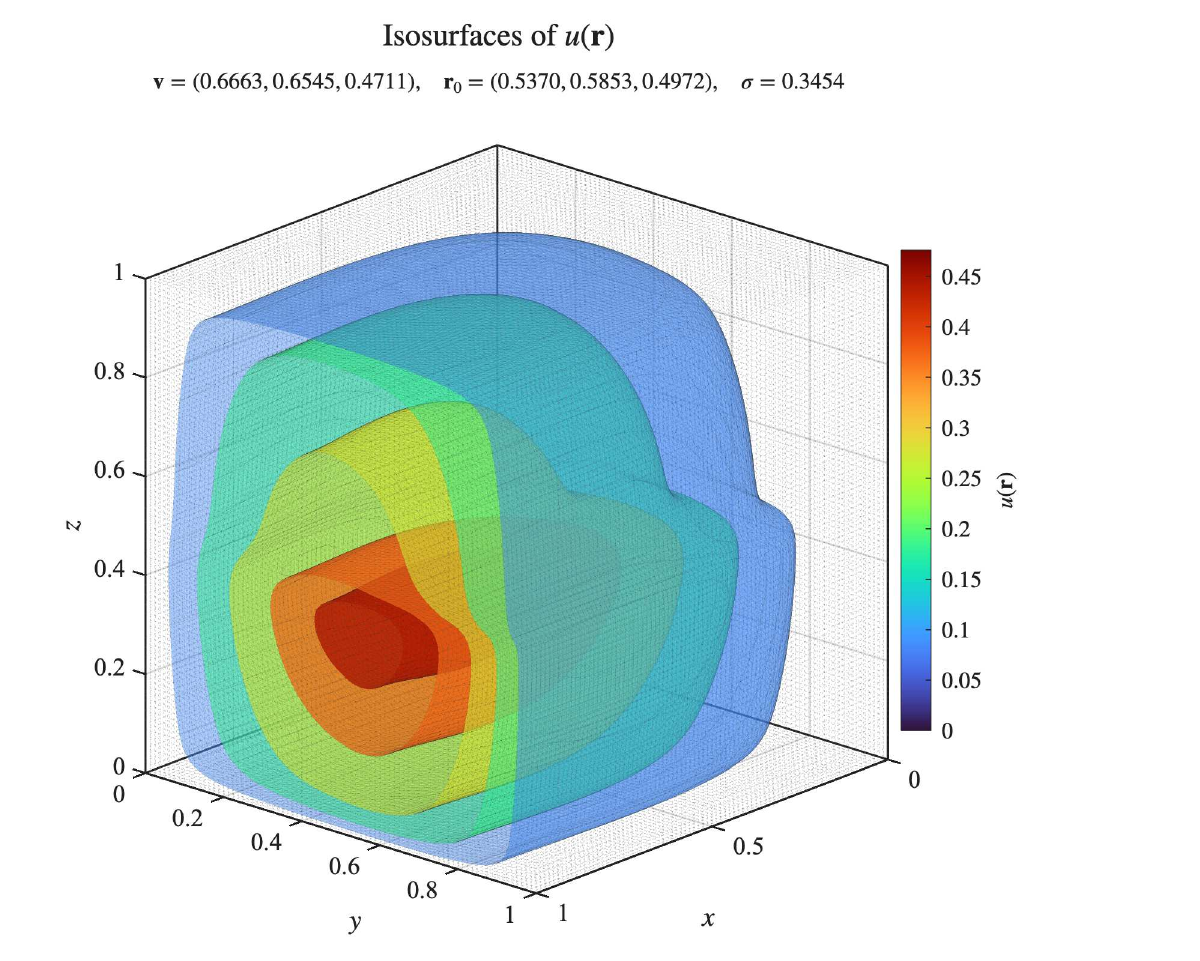}}%
          \msrbshowpanel{a}%
        \end{minipage}
    \end{minipage}\hfill%
    \begin{minipage}[c]{0.5\linewidth}
        \centering
        \begin{minipage}[b]{1.0\linewidth}\centering
          \sbox{\msrbplot}{%
            \includegraphics[trim={0 0 0 0},clip,width=\linewidth]{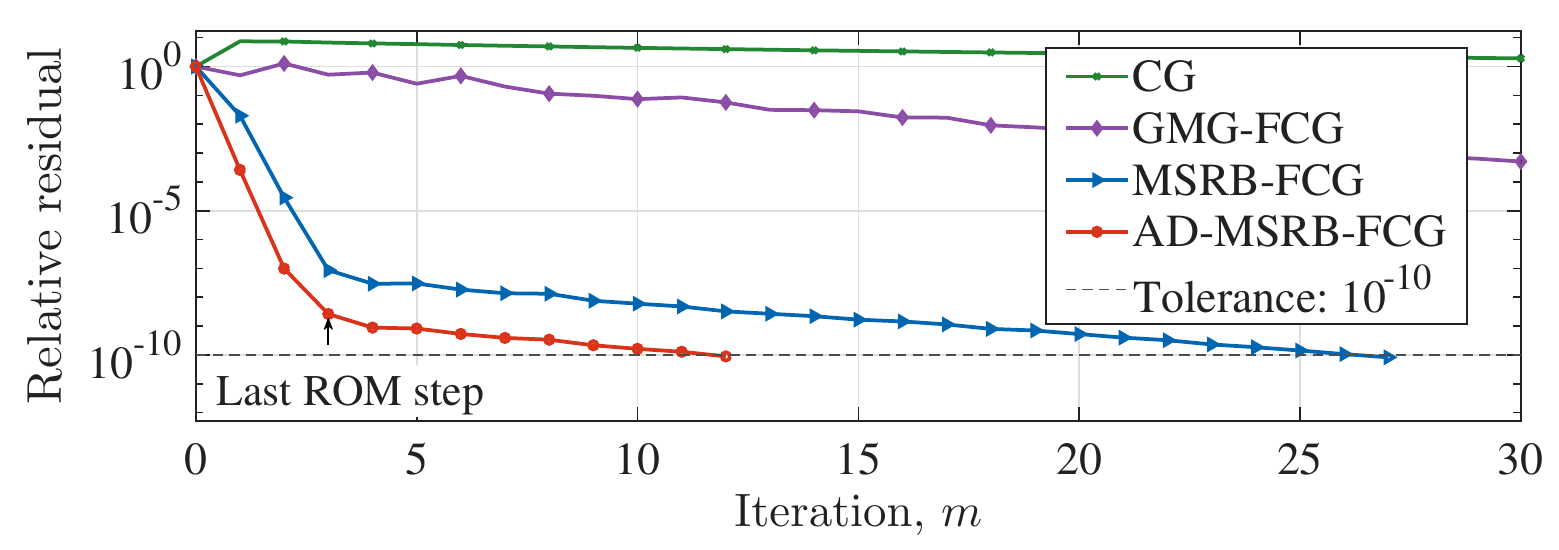}}%
          \msrbshowpanel{b}%
        \end{minipage}
        \par\smallskip
        \begin{minipage}[b]{1.0\linewidth}\centering
          \sbox{\msrbplot}{%
            \includegraphics[trim={0 0 0 0},clip,width=\linewidth]{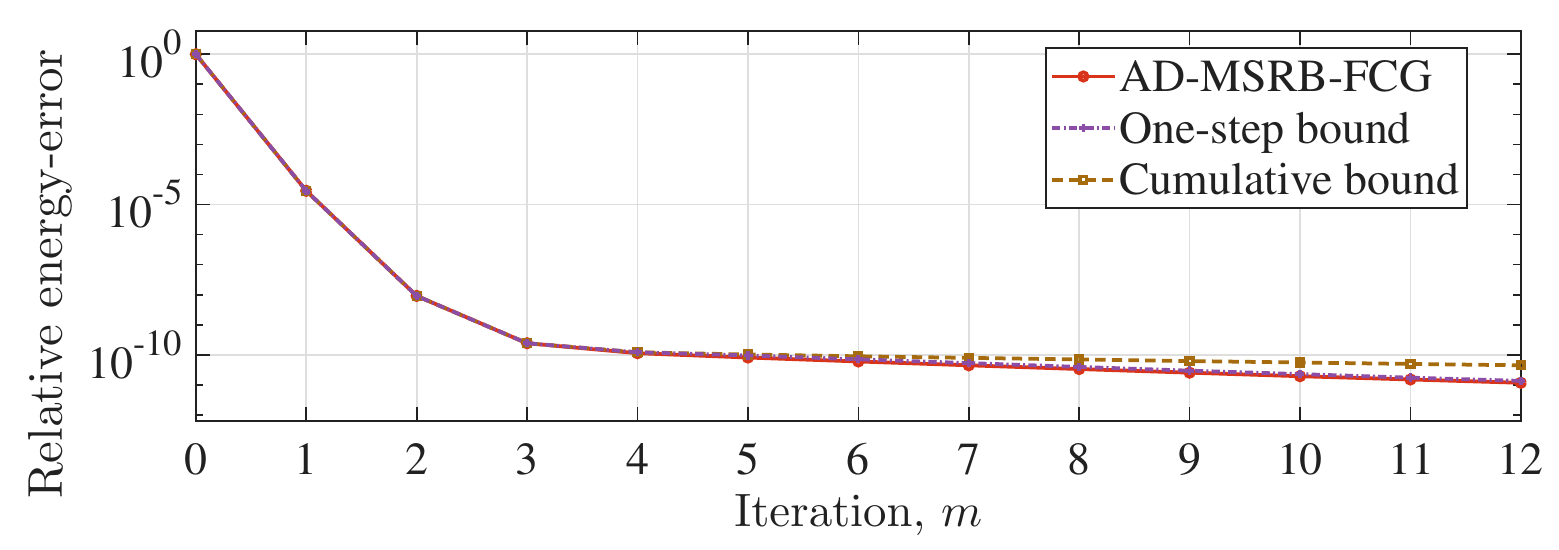}}%
          \msrbshowpanel{c}%
        \end{minipage}
    \end{minipage}
    \caption{Results for the anisotropic diffusion problem in
    Sec.~\ref{sec:anisotropy} with $N_w=3$, $t=2$,
    $\br_0=(0.5370,0.5853,0.4972)$,
    $\sigma=0.3454$, and $v_{1:3}=(0.6663,0.6545,0.4711)$.
    (a) AD-MSRB-FCG solution isosurfaces.
(b) Relative $\ell^2$-norm residual histories.
(c) Relative energy error of AD-MSRB-FCG and the corresponding one-step and cumulative bounds.}
    \label{fig:anisotropic}
\end{figure}

\textbf{Bound sharpness:}  In Fig.~\ref{fig:anisotropic}(c), the one-step bound closely tracks the true $A$-norm error, while the cumulative bound gradually becomes less sharp due to the accumulation of small overestimates in successive contraction factors.

\begin{table}[htbp]
\centering
\caption{Online performance for the anisotropic diffusion problem with $N_w=3$ and $t=2$. The loose and tight MSRB-FCG methods use fixed SVD tolerances of $10^{-3}$ and $10^{-5}$, respectively. AD-MSRB-FCG uses reduction targets $\tau_{\mathrm{rel},i}=10^{-4}\times10^{i-1}$ for $i\leq N_w$. CG fails to converge within 1,000 iterations for 2 out of 30 test parameters. The corresponding elapsed times are included in the averages.}
\label{tab:aniso_online}
\small
\setlength{\tabcolsep}{3pt}
\begin{msrbtable}%
\begin{tabular}{lccccc}
\toprule
Method & $r_{\mathrm{svd}}$ & $\overline{\mathcal R}_2$
& $\bar n_{\mathrm{iter}}$ & Speedup & $N_{\mathrm{BE}}$ \\
\midrule
CG & -- & $1.39\times10^{-10}$
& 776.0 & $1.00\times$ & -- \\
GMG-FCG & -- & $8.55\times10^{-11}$
& 91.5 & $2.00\times$ & -- \\
\midrule
MSRB-FCG (loose) & $(29,149,329)$
& $8.74\times10^{-11}$
& 29.9 & $4.53\times$ & 1201 \\
\textbf{AD-MSRB-FCG} & $(98,355,398)$
& $8.89\times10^{-11}$
& 16.3 & $5.32\times$ & 1086 \\
MSRB-FCG (tight) & $(98,444,505)$
& $8.78\times10^{-11}$
& 15.3 & $5.57\times$ & 1097 \\
\bottomrule
\end{tabular}%
\end{msrbtable}
\end{table}

\textbf{Basis storage and online convergence trade-off:} Fig.~\ref{fig:anisotropic} shows representative convergence histories, and Table~\ref{tab:aniso_online} summarizes performance over 30 test samples. AD-MSRB-FCG converges in 12 iterations, compared with 27 for MSRB-FCG with a fixed SVD tolerance of $10^{-3}$. Compared with this loose variant, AD-MSRB-FCG reduces the average iteration count and runtime by $45.5\%$ and $14.8\%$, respectively. Compared with the tight variant, it achieves comparable convergence with $19\%$ fewer basis vectors at the cost of a slightly lower speedup. AD-MSRB-FCG achieves speedups of $5.32\times$ over CG and $2.65\times$ over GMG-FCG, with the smallest break-even number among the three ROM-based methods. These results highlight the benefit of theory-guided accuracy control in balancing storage, convergence, and computational cost.

\section{Conclusion \label{sec:conclusion}}
In this work, we develop iteration-wise ROM accuracy criteria for
MSRB-preconditioned flexible Krylov methods to guide adaptive reduced
basis construction. For MSRB-FGMRES, we derive a one-step residual
bound that yields a sufficient ROM accuracy condition for achieving
a prescribed residual reduction at each iteration. For SPD systems,
we extend MSRB preconditioning to FCG and establish an exact one-step
energy-error relation. To further reduce the offline cost of basis
construction, we develop a sweep-free defect bound for RTEs and an incremental Cholesky update for ROM construction in MSRB-FCG.

Numerical experiments on radiative transfer and three-dimensional
diffusion benchmarks demonstrate that the proposed bounds closely
track solver convergence. For unseen parameter values, sweep-free AD-MSRB-FGMRES and AD-MSRB-FCG achieve online speedups of $2.8$--$4.1\times$ and $2.7$--$3.0\times$ over GMRES-DSA and GMG-FCG, respectively. By adapting ROM accuracy across iterations, the proposed methods require $19\%$--$31\%$ fewer basis vectors than their counterparts with uniformly tight SVD tolerances. Overall, the proposed approach balances basis storage and online efficiency.

A remaining limitation is that satisfying the offline criteria on a finite evaluation set does not guarantee the same convergence rate for unseen parameters. Establishing such a guarantee would require regularity assumptions on the parameter dependence of ROM preconditioning errors. In addition, random sketching could further reduce offline basis construction costs, and extending the proposed framework to nonlinear Newton--Krylov methods or Anderson acceleration is an interesting direction for future work.

\section*{Acknowledgment}
This work was partially supported by the Hong Kong Research Grants Council grants Early Career Scheme 26302724 and General Research
Fund 16306825, 16307226.

\section*{Data availability}
The source code for reproducing the numerical experiments and the Lean formalizations of the theoretical results are publicly available at
\url{https://github.com/tangniing/MSRB-krylov-analysis.git}.
The numerical data can be regenerated using the provided code or obtained from the corresponding author upon reasonable request.

\section*{CRediT authorship contribution statement}

{\bf Ning Tang:} Writing – original draft, Writing – review \& editing, Formal analysis, Visualization, Validation, Software, Methodology, Data curation, Conceptualization.

{\bf Zhichao Peng:} Writing – review \& editing, Formal analysis, Visualization, Validation, Methodology, Data curation, Conceptualization, Supervision, Funding acquisition.

\section*{Use of artificial intelligence}
The authors used AI tools to improve grammar and readability and to assist with code development. The authors reviewed and edited the resulting material and take full responsibility for the content of the article.

\appendix
\renewcommand{\thesection}{\Alph{section}}
\renewcommand{\thetable}{\arabic{table}}

\section{The Flexible Conjugate Gradient Algorithm \label{sec:FCG_Algorithm}}
Algorithm~\ref{alg:fcg} summarizes the flexible conjugate gradient (FCG) method~\cite{notay2000flexible} with pure truncation. At the $m$-th iteration, FCG($t$) orthogonalizes the preconditioned residual against the most recent $\min\{m,t\}$ search directions in the $\mathbf A_{\boldsymbol\mu}$-inner product, with $t=\infty$ recovering full orthogonalization.
\begin{algorithm}[H]
\caption{Flexible conjugate gradient method (FCG($t$))}
\label{alg:fcg}
\begin{algorithmic}[1]
\Require SPD matrix $\mathbf{A}_{\boldsymbol{\mu}}$,
right-hand side $\mathbf{f}$, initial guess $\mathbf{u}_0$,
iteration-dependent preconditioners $\{\mathbf{M}_m^{-1}\}$,
orthogonalization memory $t$, and tolerance $\mathrm{tol}$.
\State $\mathbf{r}_0=\mathbf{f}
-\mathbf{A}_{\boldsymbol{\mu}}\mathbf{u}_0, \; m=0.$
\While{$\|\mathbf{r}_m\|_2>
\mathrm{tol}\|\mathbf{r}_0\|_2$}

    \State $\mathbf{w}_m=\mathbf{M}_m^{-1}\mathbf{r}_m$

    \State $\mathbf{d}_m=\mathbf{w}_m-
    \displaystyle\sum_{k=\max\{0,m-t\}}^{m-1}
    \frac{\mathbf{w}_m^T\mathbf{A}_{\boldsymbol{\mu}}\mathbf{d}_k}
    {\mathbf{d}_k^T\mathbf{A}_{\boldsymbol{\mu}}\mathbf{d}_k}
    \mathbf{d}_k$

    \State $\alpha_m=
    \dfrac{\mathbf{r}_m^T\mathbf{d}_m}
    {\mathbf{d}_m^T\mathbf{A}_{\boldsymbol{\mu}}\mathbf{d}_m}$

    \State $\mathbf{u}_{m+1}
    =\mathbf{u}_m+\alpha_m\mathbf{d}_m$

    \State $\mathbf{r}_{m+1}
    =\mathbf{r}_m-\alpha_m
    \mathbf{A}_{\boldsymbol{\mu}}\mathbf{d}_m$

    \State $m\gets m+1$

\EndWhile
\State \Return $\mathbf{u}_m$
\end{algorithmic}
\end{algorithm}

\section{Effect of the Evaluation Sample Size on the Pin-Cell Problem \label{appendix:evaluation_sample}}
Table~\ref{tab:pincell-direct-evaluation} summarizes the effect of the sample size used for direct defect evaluation in the pin-cell problem.
\begin{table}[H]
  \centering
  \small
  \caption{
Effect of the evaluation sample size on direct defect evaluation for the pin-cell problem with $\tau_{\mathrm{rel},1}=\tau_{\mathrm{rel},2}=10^{-2}$ (Sec.~\ref{sec:pin-cell}). The average evaluation cost per level and online speedup are relative to GMRES-DSA ($136.22\,\mathrm{s}$).}
  \label{tab:pincell-direct-evaluation}
  \setlength{\tabcolsep}{3pt}
\begin{msrbtable}%
\begin{tabular}{ccccccc}
    \toprule
    $N_{\rm eva}$ & $\varepsilon_{\rm svd}$ & $r_{\rm svd}$ &
    $\overline{T}_{\rm eva}$ & $\bar n_{\rm sweep}$ & Speedup  & $N_{\mathrm{BE}}$\\
    \midrule
    1  & $(10^{-2},10^{-4})$ & $(3,15)$ & 18.55 \%  & 10.3 & $1.45\times$ & 243\\
    10 & $(10^{-3},10^{-4})$ & $(5,18)$ & 185.41 \% & 8.9 & $1.67\times$ & 197 \\
    49 & $(10^{-3},10^{-4})$ & $(5,18)$ & 887.92 \% & 8.9  & $1.68\times$ & 230 \\
    \bottomrule
  \end{tabular}%
\end{msrbtable}
  \par\smallskip
  \begin{minipage}{\linewidth}
    \footnotesize
    \textit{Note.} For $N_{\mathrm{eva}}=10$, differences in speedup and $N_{\mathrm{BE}}$ arise from timing variations between runs. The mean online solve time was $77.69\,\mathrm{s}$ ($1.75\times$) in the earlier run (Sec.~\ref{sec:pin-cell}) and $81.60\,\mathrm{s}$ ($1.67\times$) in the current run.
  \end{minipage}
\end{table}

\bibliographystyle{elsarticle-num}
\bibliography{ref}
\end{document}